\pdftrailerid{}
\documentclass[a4paper,12pt]{amsart}
\usepackage{amsmath}
\usepackage{amssymb}
\usepackage{amscd}
\usepackage{mathrsfs}
\usepackage{url}
\usepackage[all]{xy}
\usepackage{graphicx}
\theoremstyle{plain} 
\newtheorem{theorem}{\indent\sc Theorem}[section]
\newtheorem{lemma}[theorem]{\indent\sc Lemma}
\newtheorem{corollary}[theorem]{\indent\sc Corollary}
\newtheorem{proposition}[theorem]{\indent\sc Proposition}

\theoremstyle{definition} 
\newtheorem{definition}[theorem]{\indent\sc Definition}
\newtheorem{remark}[theorem]{\indent\sc Remark}
\newtheorem{example}[theorem]{\indent\sc Example}

\newtheorem{question}[theorem]{\indent\sc Question}

\newcommand{\U}{\mathrm U}

\usepackage[T1]{fontenc}
\usepackage{lmodern}
\usepackage{mathtools}
\usepackage{enumitem}
\allowdisplaybreaks[2]
\newcommand{\OO}{\mathcal O}
\newcommand{\C}{\mathbb C}
\newcommand{\R}{\mathbb R}
\newcommand{\Z}{\mathbb Z}
\newcommand{\GL}{\mathrm{GL}}
\newcommand{\Hom}{\operatorname{Hom}}

\newcommand{\shHom}{\mathcal{H}\!om}

\newcommand{\Image}{\operatorname{Image}}

\newcommand{\ExtOp}{\mathsf E}
\newcommand{\Cech}{\v{C}ech}

\usepackage{booktabs,longtable,array}
\usepackage{float}

\usepackage[hidelinks,unicode]{hyperref}
\theoremstyle{definition}
\newtheorem{condition}{Condition}

\newcommand{\reg}{\mathrm{reg}}
\newcommand{\sing}{\mathrm{sing}}
\newcommand{\Reg}{\mathrm{reg}}
\newcommand{\Sing}{\mathrm{sing}}

\newcommand{\norm}[1]{\lVert#1\rVert}

\setlist[enumerate]{itemsep=.3em,topsep=.3em}
\hypersetup{pdftitle={Ueda-type linearization for singular curves},pdfauthor={Takayuki Koike}}
\title[Ueda-type linearization for singular curves]{Ueda-type linearization for singular curves}
\author[Takayuki Koike]{Takayuki Koike}
\address{Division of Mathematics\\
Institute of Pure and Applied Sciences\\
University of Tsukuba\\
1-1-1 Tennodai, Tsukuba\\
Ibaraki 305-8571\\
Japan}
\email{tkoike@math.tsukuba.ac.jp}
\date{}
\begin{document}
\raggedbottom
\pagestyle{plain}
\thispagestyle{plain}
\begin{abstract}
We give a generalization of Ueda's linearization theorem to connected compact reduced curves, possibly singular, with unitary flat normal line bundles in non-singular complex surfaces.
The proof uses Hermite's interpolation formula to extend holomorphic functions from a curve with $L^\infty$ estimates on suitably chosen neighborhoods of singular points. 
\end{abstract}
\maketitle
\enlargethispage{2pt}
\section{Introduction}\label{sec:introduction}
We study neighborhoods of compact curves in non-singular complex surfaces.
Let $S$ be a non-singular complex surface and let $C\subset S$ be a connected compact reduced complex curve.

When $C$ is non-singular and its normal line bundle is unitary flat, Ueda studied the neighborhood of $C$ by comparing $[C]$ with $\widetilde{N_{C/S}}$, where $[C]$ is the holomorphic line bundle on $S$ associated with the divisor $C$, $N_{C/S}:=[C]|_C$ is the normal line bundle of $C$ in $S$, and $\widetilde{N_{C/S}}$ is its unitary flat extension to a neighborhood of $C$ \cite{Ueda}.
Under suitable conditions on $N_{C/S}$, he proved that if these two line bundles are formally isomorphic along $C$, then they are holomorphically isomorphic on a sufficiently small neighborhood of $C$ \cite[Theorem 3]{Ueda}.
This holomorphic isomorphism means that the local defining functions of $C$ can be chosen so that on each overlap one is obtained from the other by multiplication by a constant of absolute value $1$.
We refer to this result as \emph{Ueda's linearization theorem}.
Building on \cite{Koi17} for curves with nodes and \cite{KoiU24} for an ordinary cusp, we establish Ueda-type linearization for reduced curves with more general singularities in the present paper.

Following the non-singular case, in this paper we also write $N_{C/S}:=[C]|_C$ and call this restriction the \emph{normal line bundle} of $C$ in $S$ even when $C$ has singularities.
We write
\[
 \mathcal P(C):=\Image\bigl(H^1(C,\underline{\U(1)}_C)
             \longrightarrow\operatorname{Pic}(C)\bigr)
\]
for the group of isomorphism classes of unitary flat holomorphic line bundles, where $\underline{\U(1)}_C$ is the sheaf of locally constant functions with values in the complex numbers of absolute value $1$.
Note that the group operation on $\mathcal P(C)$ is tensor product, and its identity element $\mathbb I_C$ is the class of the trivial holomorphic line bundle.
Note also that the isomorphism class of the flat structure is uniquely determined by the holomorphic line bundle
(Corollary~\ref{cor:flat-hom}; see also \cite[Lemma III.2.130]{ANNS}).

When $N_{C/S}\in\mathcal P(C)$, its unitary flat extension $\widetilde{N_{C/S}}$ to a neighborhood of $C$ also exists in this setting and is unique as a germ along $C$
\cite[Lemma 2.1, Remark 3.3]{FPLB}.
To formulate the comparison of $[C]$ and $\widetilde{N_{C/S}}$ precisely, let $i\colon C\hookrightarrow S$ be the inclusion and let $\mathcal I_C\subset\OO_S$ be the defining ideal sheaf of $C$.
We write
\[
 C_\infty:=\Bigl(C,\varprojlim_{\mu\geq0} i^{-1}(\OO_S/\mathcal I_C^{\mu+1})\Bigr)
\]
for the formal neighborhood of $C$ in $S$.
For $N_{C/S}\in\mathcal P(C)$, the \emph{formal-principle question} is whether triviality of $[C]\otimes\widetilde{N_{C/S}}^{-1}$ on $C_\infty$ implies holomorphic triviality on a sufficiently small neighborhood of $C$
\cite[Introduction, \S3.2]{FPLB} (see also \cite[Chapter IV, \S\S6, 8]{ANNS}).

To state our main results, we use the following terminology.
A \emph{local defining system} for $C$ is a family $\{(V_j,u_j)\}_{j\in J}$, where
$\{V_j\}_{j\in J}$ is a finite open cover of a neighborhood of $C$ and
$u_j\in\OO_S(V_j)$ generates $\mathcal I_C|_{V_j}$ for every $j\in J$.
When $N_{C/S}\in\mathcal P(C)$, the pair $(C,S)$ is said to be of \emph{infinite type}
if $[C]\otimes\widetilde{N_{C/S}}^{-1}$ is trivial on $C_\infty$.
Equivalently, for each finite order, one can choose a local defining system
linearized to that order in the sense of Definition~\ref{def:type}
(Remark~\ref{rem:formal-line-bundle}).
Our first result concerns the case where $N_{C/S}$ is a torsion element of $\mathcal P(C)$.

\begin{theorem}\label{thm:main}
Let $S$ be a non-singular complex surface and let $C\subset S$ be a connected compact reduced curve.
Assume that $N_{C/S}$ is a torsion element of $\mathcal P(C)$, and let $m$ be its order. The following three conditions are equivalent.
\begin{enumerate}[label=(\roman*)]
\item $(C,S)$ is of infinite type.
\item There is a local defining system $\{(V_j,u_j)\}_{j\in J}$ such that, for every $j,k\in J$, there is a locally constant function
$t_{jk}\colon V_j\cap V_k\to\{t\in\C\mid t^m=1\}$ satisfying $u_j=t_{jk}u_k$ on $V_j\cap V_k$.
\item There exist a neighborhood $V$ of $C$ and a proper surjective holomorphic map $f\colon V\to\Delta$ such that
$f^*\{0\}=mC$ as divisors, where $\Delta\subset \mathbb{C}$ is the unit disc.
\end{enumerate}
\end{theorem}

If $C$ is locally irreducible at every point, then $\mathcal P(C)$ is naturally a real torus
(Corollary~\ref{cor:unibranch-estimate}). Let $d$ be a Euclidean distance on this torus (see also \S\ref{subsec:torus}).
We say that $L\in\mathcal P(C)$ is \emph{Diophantine} if there exist constants $c,\alpha>0$ such that
\[
 d(\mathbb I_C,L^\mu)\geq c\mu^{-\alpha}\qquad(\mu\in\Z_{\geq1}).
\]
This property is independent of the choice of Euclidean distance
(\cite[\S4.1]{Ueda}; \cite[Definition 1.3, Appendix A.3]{KU19}).

\begin{theorem}\label{thm:main-diophantine}
Let $S$ be a non-singular complex surface and let $C\subset S$ be a connected compact reduced curve that is locally irreducible at every point.
Assume that $N_{C/S}\in\mathcal P(C)$ and it is Diophantine.
Then $(C,S)$ is of infinite type if and only if one can choose a local defining system
$\{(V_j,u_j)\}_{j\in J}$ on a neighborhood of $C$ such that, for every $j,k\in J$, 
$u_j=t_{jk}u_k$ holds on $V_j\cap V_k$ for a locally constant function
$t_{jk}\colon V_j\cap V_k\to\U(1)$. 
\end{theorem}

The Diophantine hypothesis cannot simply be dropped: even for a non-singular
curve, infinite type need not imply holomorphic linearizability, as shown by
Ueda's example in \cite[\S5.4]{Ueda}.
A related example for a nodal rational curve is given in
\cite[Example~2.3]{Koi22Arnold}.

More generally, for a reduced local complete intersection $Z$ of pure codimension $r$ in a complex manifold $X$,
we write $N_{Z/X}$ for the holomorphic vector bundle corresponding to the dual of $\mathcal I_Z/\mathcal I_Z^2$ and call it the \emph{normal vector bundle} of $Z$ in $X$.
When this bundle is unitary flat, we likewise define infinite type by the linearizability of local defining maps to every finite order (Definition~\ref{def:type}).
We also denote by $\mathcal P(Z)$ the group of isomorphism classes of unitary flat holomorphic line bundles on $Z$.
The proofs of Theorems~\ref{thm:main} and~\ref{thm:main-diophantine}, as well as the more general linearization criterion below, follow Ueda's basic strategy \cite[\S\S4.2--4.3]{Ueda}.
In the curve case, one starts with a finite Stein cover $\{U_j\}$ of $C$, chooses neighborhoods $V_j$ and local defining functions $s_j$ whose first-order transitions agree with the prescribed unitary flat structure, and seeks corrected defining functions $u_j$ satisfying $u_j=t_{jk}u_k$ on overlaps.
The infinite-type assumption allows successive corrections at each finite order, while obtaining a holomorphic linearization requires estimates ensuring convergence.
Building on the higher-codimensional argument of \cite{Koi20} and the constructions for singular curves in \cite{Koi17,KoiU24}, we formulate the requirements on the covers, bounded holomorphic extensions, and transverse coordinates needed for this strategy as Conditions I--V in \S \ref{subsec:common-setting}.
Under these conditions and suitable estimates on the cohomological and extension constants, Theorem~\ref{thm:criterion} gives a linearization criterion for connected compact reduced local complete intersections with isolated singularities.
The main contribution to the proofs of Theorems~\ref{thm:main} and~\ref{thm:main-diophantine} lies rather in constructing covers and local defining systems satisfying these conditions for arbitrary singularities of reduced curves in non-singular complex surfaces.

We do not know whether the covers and local defining systems required by Theorem~\ref{thm:criterion} can be constructed for general isolated singularities (see \S\ref{sec:discussion}).
Nevertheless, the criterion has a concrete application in higher codimension.
Combining the construction for certain locally planar curves in threefolds given in \S\ref{subsec:threefold-proof} with corollaries of Theorem~\ref{thm:criterion}, we obtain the following corollary.
\begin{corollary}\label{cor:threefold-cusp}
Let $X$ be a non-singular complex threefold and let $Z\subset X$ be a connected compact reduced curve that is locally irreducible at every point.
Assume that near each singular point $p$ there are holomorphic coordinates $(x,y,z)$ centered at $p$ and a defining function $\sigma_p(x,y)$ for a reduced plane curve through the origin such that
$\mathcal I_Z=(\sigma_p(x,y),z)$.
Suppose that there exists $L\in\mathcal P(Z)$ such that $N_{Z/X}\cong L\oplus L$ and that $L$ is torsion or Diophantine.
If $(Z,X)$ is of infinite type, then one can choose a finite open cover $\mathcal V=\{V_j\}_{j\in J}$ of a neighborhood of $Z$ and a local defining system $\{(V_j,u_j)\}_{j\in J}$ with
\[
 u_j=\begin{pmatrix}u_j^1 \\ u_j^2\end{pmatrix}
\]
such that the functions $u_j^1,u_j^2\in\OO_X(V_j)$ generate $\mathcal I_Z|_{V_j}$ for every $j\in J$ and satisfy
\[
 u_j^1=t_{jk}u_k^1,\qquad u_j^2=t_{jk}u_k^2
 \quad\text{on }V_j\cap V_k
\]
for every $j,k\in J$, where $t_{jk}\colon V_j\cap V_k\to\U(1)$ are locally constant functions whose restrictions to $Z\cap V_j\cap V_k$ are the transitions of flat frames of the dual bundle of $L$.
\end{corollary}

The paper is organized as follows. 
In \S\ref{sec:preliminaries}, we prepare one-variable interpolation, bounded \Cech{} coboundaries, flat vector bundles, and the covering conditions, and conclude with an outline of the induction for linearization.
In \S\ref{sec:formal-general}, we describe lifting obstructions and Ueda classes and prove the linearization criterion.
In \S\ref{sec:extensions}, we establish local bounded extensions for reduced plane curves.
In \S\ref{sec:construction}, we construct covers along curves in surfaces and prove the main theorems.
In \S\ref{sec:generalization}, we give an application to locally planar curves in threefolds and then discuss questions concerning generalizations.

\subsection*{Notation and conventions}
\begin{itemize}[leftmargin=1.6em,itemsep=.1em]
\item $\Z,\R,\C$ denote the ring of integers, the field of real numbers, and the field of complex numbers, respectively, and $\C^*:=\C\setminus\{0\}$.
We also regard $\R$ and $\C$ as the Euclidean line and plane, respectively.
\item For $n\in\Z$, $\Z_{\geq n}$ denotes the set of integers greater than or equal to $n$.
\item For $r\in\Z_{\geq1}$, $\U(r)$ is the unitary group, $\GL(r,\C)$ is the group of invertible $r\times r$ complex matrices, and $\mathbb I_r$ is the $r\times r$ identity matrix.
\item For $d\in\Z_{\geq1}$ and $v=(v_1,v_2,\ldots,v_d)\in\C^d$, write
$\norm v:=(\sum_{\lambda=1}^d|v_\lambda|^2)^{1/2}$ for the Euclidean norm and
$\norm v_\infty:=\max_{1\leq\lambda\leq d}|v_\lambda|$ for the maximum norm.
The same notation applies to the transpose ${}^tv$.
\item For $a>0$, put $\Delta_a:=\{\zeta\in\C\mid |\zeta|<a\}$ and $\Delta:=\Delta_1$.
The notation $W\Subset V$ means that $\overline W$ is a compact subset of $V$.
\item For an indeterminate $t$, $\C\{t\}$ denotes the ring of convergent power series in $t$.
\item Complex spaces are assumed to be Hausdorff, second-countable complex analytic spaces. The structure sheaf of a complex space $Z$ is denoted by $\OO_Z$.
\item The regular and singular loci of a reduced complex space $Z$ are denoted by $Z_{\Reg}$ and $Z_{\Sing}$, respectively.
\item If $Z$ is a complex space, $\mathcal F$ is a sheaf on $Z$, and $U\subset Z$ is open, then $\Gamma(U,\mathcal F)$ denotes the set of sections of $\mathcal F$ over $U$: i.e., $\Gamma(U,\mathcal F):=\mathcal{F}(U)$.
\item Let $Z$ be a complex space, $\mathcal F$ a sheaf of abelian groups on $Z$, and $\mu\in\Z_{\geq0}$.
We denote the sheaf cohomology group by $H^\mu(Z,\mathcal F)$. For an open cover $\mathcal U$,
$\check C^\mu(\mathcal U,\mathcal F)$, $\check Z^\mu(\mathcal U,\mathcal F)$, and $\check B^\mu(\mathcal U,\mathcal F)$ denote the groups of \Cech{} cochains, cocycles, and coboundaries, respectively.
For their definitions and their relation to sheaf cohomology, see also \cite[\S2.2]{FPLB}.
\item A holomorphic vector bundle on a reduced complex space $Z$ is a complex vector bundle of finite rank whose transition matrices for local trivializations are holomorphic.
The rank is locally constant. The sheaf of holomorphic sections of a holomorphic vector bundle $E\to Z$ is denoted by $\OO_Z(E)$.
It is a locally free $\OO_Z$-module of finite rank, and conversely such locally free sheaves correspond to holomorphic vector bundles
\cite[Proposition III.2.58]{ANNS}. A bundle of rank $1$ is called a holomorphic line bundle.
The trivial holomorphic line bundle is denoted by $\mathbb I_Z$.
\item If $Z$ is a complex space and $G$ is a group, then $\underline G_Z$ is the sheaf of locally constant $G$-valued functions.
\item Let $\OO_Z^*$ be the sheaf of units in the structure sheaf $\OO_Z$.
Then $\operatorname{Pic}(Z):=H^1(Z,\OO_Z^*)$ is the group of isomorphism classes of holomorphic line bundles.
\item If $X$ is a complex manifold and $Z\subset X$ is a closed analytic subspace, its defining ideal sheaf is denoted by
$\mathcal I_Z\subset\OO_X$.
\item On a reduced complex space $U$, put
$H^\infty(U):=\{f\in\OO_U(U)\mid \sup_U|f|<\infty\}$ and $\norm f_{L^\infty(U)}:=\sup_U|f|$.
\item For a holomorphic line bundle $L$ and $\mu\in\Z_{\geq0}$, write $L^\mu:=L^{\otimes\mu}$, $L^{-1}:=L^*$ (the dual of $L$), and $L^{-\mu}:=(L^*)^{\otimes\mu}$.
The notation $S^\mu E$ denotes the $\mu$-th symmetric tensor power of a holomorphic vector bundle $E$.
\item 
For $\alpha=(\alpha_1,\alpha_2,\ldots,\alpha_r)\in(\Z_{\geq0})^r$, put $|\alpha|:=\alpha_1+\alpha_2+\cdots+\alpha_r$ and $\alpha!:=\alpha_1!\alpha_2!\cdots\alpha_r!$.
For $w={}^t(w_1,w_2,\ldots,w_r)$, write $w^\alpha:=\prod_{\lambda=1}^r w_\lambda^{\alpha_\lambda}$.
\end{itemize}

\vskip3mm
\subsection*{Acknowledgements}
While investigating the role of bounded holomorphic extensions in the linearization problem for neighborhoods of singular complex analytic spaces, the author became acquainted with the extension results in \cite{H87} and related works. To gain a better understanding of these results, the author asked ChatGPT (OpenAI) to explain the underlying ideas in elementary model cases. Through these explanations, the author became familiar with Hermite's interpolation formula, which provided a starting point for the approach developed in this paper.
This work was supported by JSPS KAKENHI Grant Number JP23K03119 (Grant-in-Aid for Scientific Research (C)). The preparation of the figures in this paper was supported by MEXT Supporting Pioneering Research through AI for 1,000 Discovery challenges Program (SPReAD) Japan Grant Number JPMXP1726263378, under the research project ``AI-assisted visualization for geometric intuition in several complex variables'' (June 2026--January 2027). The figures were prepared with the assistance of ChatGPT, using a subscription funded by this project, and benefited from the visualization techniques for several complex variables developed within the project.

\vskip3mm
\subsection*{Declaration of generative AI use. }
ChatGPT (OpenAI) was used for preparing figures and assistance with manuscript preparation and language editing. 
The original mathematical contributions are the author's. The author takes full responsibility for the mathematical content and the final manuscript.

\section{Preliminaries}\label{sec:preliminaries}
\subsection{One-variable interpolation and holomorphic remainders}\label{subsec:interpolation}
For $\kappa\in\Z_{\geq1}$, choose $\kappa$ distinct points $a_1,a_2,\ldots,a_\kappa\in\C$ and values $c_1,c_2,\ldots,c_\kappa\in\C$.
The unique polynomial of degree at most $\kappa-1$ satisfying $R(a_\lambda)=c_\lambda$ for $1\leq\lambda\leq\kappa$ is the \emph{Lagrange interpolation polynomial}
\[
 R(z)=\sum_{\lambda=1}^{\kappa}c_\lambda
       \prod_{\substack{1\leq i\leq\kappa\\i\ne\lambda}}
       \frac{z-a_i}{a_\lambda-a_i}.
\]
Let $b_0,b,\delta$ be positive real numbers with $b_0<b$.
If $a_\lambda\in\Delta_{b_0}$ and $|a_\lambda-a_i|\geq\delta$ whenever $i\ne\lambda$, this formula gives
\begin{equation}\label{eq:lagrange-bound}
 \norm R_{L^\infty(\Delta_b)}\leq
 \kappa\left(\frac{b+b_0}{\delta}\right)^{\kappa-1}
       \max_{1\leq\lambda\leq\kappa}|c_\lambda|.
\end{equation}
The separation condition is essential for a bound in terms of the values at the interpolation points.
Indeed, for $0<\varepsilon<b_0$, the polynomial interpolating $1,-1$ at $\varepsilon,-\varepsilon$ is $R(z)=z/\varepsilon$.
Thus $\norm R_{L^\infty(\Delta_b)}=b/\varepsilon\to\infty$ as $\varepsilon\searrow 0$, although the prescribed values remain bounded.

For the values of a holomorphic function, \emph{Hermite's interpolation formula} \cite{Hermite} gives an integral representation that also allows the interpolation points to coincide.
Let $\kappa\in\Z_{\geq1}$, and let $\theta,\rho$ be real numbers with $0<\theta<\rho<1$.
Choose $a_1,a_2,\ldots,a_\kappa\in\Delta_\theta$, allowing repetitions, and put $Q(z):=\prod_{\lambda=1}^{\kappa}(z-a_\lambda)$.
For $f\in\OO_\Delta(\Delta)$, define
\[
 (\mathsf R_Qf)(z):=\frac{1}{2\pi\sqrt{-1}}
 \int_{|\zeta|=\rho}f(\zeta)
 \frac{Q(\zeta)-Q(z)}{(\zeta-z)Q(\zeta)}\,d\zeta\qquad(z\in\C).
\]
The quotient $(Q(\zeta)-Q(z))/(\zeta-z)$ is understood as a polynomial.
We record the holomorphic remainder properties needed below.

\begin{lemma}\label{lem:cauchy-interpolation}
Let $\kappa,\theta,\rho,a_1,a_2,\ldots,a_\kappa,Q$ and $\mathsf R_Q$ be as defined above.
For every $f\in\OO_\Delta(\Delta)$, $\mathsf R_Qf$ is a polynomial of degree at most $\kappa-1$, independent of $\rho$, and $f-\mathsf R_Qf$ is holomorphically divisible by $Q$ on $\Delta$.
If $a_1,a_2,\ldots,a_\kappa$ are distinct, then $\mathsf R_Qf$ is the Lagrange interpolation polynomial for the values $f(a_1),f(a_2),\ldots,f(a_\kappa)$ at these points.
\end{lemma}
\begin{proof}
The expression $(Q(\zeta)-Q(z))/(\zeta-z)$ is a polynomial in $z$ of degree at most $\kappa-1$.
By the Cauchy formula, for $z\in\Delta_\rho$,
\[
 f(z)-(\mathsf R_Qf)(z)
 =Q(z)\cdot\frac{1}{2\pi\sqrt{-1}}
   \int_{|\zeta|=\rho}\frac{f(\zeta)}{(\zeta-z)Q(\zeta)}\,d\zeta.
\]
The right-hand side is the product of $Q(z)$ and a holomorphic function on $\Delta_\rho$.
All zeros of $Q$ lie in $\Delta_\theta$, so the quotient $(f-\mathsf R_Qf)/Q$ is holomorphic on all of $\Delta$.
Two polynomials of degree at most $\kappa-1$ with this remainder property differ by a polynomial divisible by $Q$, and hence are equal.
This proves independence of $\rho$ and, when the points are distinct, identifies $\mathsf R_Qf$ with the Lagrange interpolation polynomial.
\end{proof}

\subsection{Bounded \Cech{} coboundaries and overlaps used for estimates}\label{subsec:KS}
In this subsection, let $Z$ be a compact reduced complex space and let $E$ be a holomorphic vector bundle of finite rank on $Z$.
Fix a continuous Hermitian metric $h$ on $E$. Let $\mathcal U=\{U_j\}_{j\in J}$ be a finite open cover of $Z$.
Write $U_{jk}:=U_j\cap U_k$. For
\[
 a=\{(U_j,a_j)\}_{j\in J}\in\check C^0(\mathcal U,\OO_Z(E)),\qquad
 g=\{(U_{jk},g_{jk})\}_{j,k\in J}\in\check C^1(\mathcal U,\OO_Z(E)),
\]
define
\[
 \norm a_{\mathcal U,h}:=\max_{j\in J}\sup_{p\in U_j}|a_j(p)|_h,
 \qquad
 \norm g_{\mathcal U,h}:=\max_{j,k\in J}\sup_{p\in U_{jk}}|g_{jk}(p)|_h,
\]
where the supremum over the empty set is taken to be $0$.
Comparing sections in the same fiber, we use the convention
\[
 \check\delta a:=\{(U_{jk},-a_j+a_k)\}_{j,k\in J}
\]
and call $a$ a \emph{primitive} of $g$ if $\check\delta a=g$.

For line bundles on non-singular compact complex manifolds, the following estimate is due to Kodaira--Spencer \cite[Lemma 2, \S6]{KS}. 
Although the proof is almost the same as the original one, we include a proof for completeness.

\begin{lemma}\label{lem:KS}
Let $Z$ be a compact reduced complex space, $E$ a holomorphic vector bundle of finite rank on $Z$, and $h$ a continuous Hermitian metric on it.
For every finite open cover $\mathcal U$ of $Z$, there exists a constant $K=K(Z,\mathcal U,E,h)>0$ such that for every bounded
$g=\{(U_{jk},g_{jk})\}_{j,k\in J}\in\check B^1(\mathcal U,\OO_Z(E))$ one can choose $a=\{(U_j,a_j)\}_{j\in J}\in\check C^0(\mathcal U,\OO_Z(E))$ with $\check\delta a=g$ such that 
\[
 \norm a_{\mathcal U,h}\leq K\norm g_{\mathcal U,h}
\]
holds. 
\end{lemma}
\begin{proof}
We first show that every holomorphic primitive of a bounded coboundary is bounded.
For each $p\in Z$, choose a neighborhood with $p\in W_p\Subset U_{j(p)}$.
Cover $Z$ by finitely many $W_p$, and let $U'_j$ be the union of the chosen neighborhoods with the same index.
Then $U'_j\Subset U_j$, and $\mathcal U'=\{U'_j\}_{j\in J}$ is an open cover of $Z$.
Let $g\in\check B^1(\mathcal U,\OO_Z(E))$ be bounded, and choose $b=\{(U_j,b_j)\}_{j\in J}\in\check C^0(\mathcal U,\OO_Z(E))$ satisfying $\check\delta b=g$.
Take $j\in J$. 
For any $p\in U_j$, one can take $k\in J$ such that $p\in U_k'$, since $\mathcal{U}'$ covers $Z$. 
As $|b_j(p)|_h\leq |b_k(p)|_h+|g_{jk}(p)|_h$ for $p\in U_j\cap U'_k$, we have
\begin{equation}\label{eq:bounded-by-small}
 \norm b_{\mathcal U,h}\leq\max_{k\in J}\sup_{U'_k}|b_k|_h+\norm g_{\mathcal U,h}<\infty.
\end{equation}
Therefore $\iota(g):=\inf_{\check\delta b=g}\norm b_{\mathcal U,h}$ is finite.

Suppose that no constant $K$ as in the lemma exists.
For each $\lambda\in\Z_{\geq1}$, choose a bounded nonzero coboundary $\widehat g^{(\lambda)}$ such that every primitive $b$ satisfies
$\norm b_{\mathcal U,h}>\lambda\norm{\widehat g^{(\lambda)}}_{\mathcal U,h}$.
Then $\iota(\widehat g^{(\lambda)})\geq\lambda\norm{\widehat g^{(\lambda)}}_{\mathcal U,h}>0$.
Dividing $\widehat g^{(\lambda)}$ by $\iota(\widehat g^{(\lambda)})$, we obtain
\[
 g^{(\lambda)}=\{(U_{jk},g_{jk}^{(\lambda)})\}_{j,k\in J}
 \in\check B^1(\mathcal U,\OO_Z(E))\qquad(\lambda\in\Z_{\geq1})
\]
such that $\iota(g^{(\lambda)})=1$ for every $\lambda$ and
$\norm{g^{(\lambda)}}_{\mathcal U,h}\leq\lambda^{-1}\longrightarrow0$ $(\lambda\to\infty)$.
By the definition of the infimum, for each $\lambda$ choose
\[
 b^{(\lambda)}=\{(U_j,b_j^{(\lambda)})\}_{j\in J}
 \in\check C^0(\mathcal U,\OO_Z(E))
\]
so that $\check\delta b^{(\lambda)}=g^{(\lambda)}$ and $\norm{b^{(\lambda)}}_{\mathcal U,h}\leq2$.
Compare the metric with the standard norm in local holomorphic frames and apply Montel's theorem.
At singular points, use a local embedding and the bounded extension with shrinking in \cite[Lemma 3.1]{FP01}, component by component, to apply the theorem to holomorphic functions on the ambient space.
After passing to a subsequence, we obtain $b_j^{(\lambda)}\to b_j$ $(\lambda\to\infty)$ uniformly on compact subsets of each $U_j$, and the limits are holomorphic in the sense of the structure sheaf.
The cochain $b=\{(U_j,b_j)\}_{j\in J}$ satisfies $\check\delta b=0$.
Applying \eqref{eq:bounded-by-small} to $b^{(\lambda)}-b$ gives
\[
 \norm{b^{(\lambda)}-b}_{\mathcal U,h}
 \leq\max_{k\in J}\sup_{U'_k}|b_k^{(\lambda)}-b_k|_h+
       \norm{g^{(\lambda)}}_{\mathcal U,h}\longrightarrow0\qquad(\lambda\to\infty).
\]
Since $\check\delta(b^{(\lambda)}-b)=g^{(\lambda)}$, this contradicts $\iota(g^{(\lambda)})=1$.
\end{proof}

In Ueda's proof of his linearization theorem, the estimate in Lemma~\ref{lem:KS} is used together with an indexed shrinking of the original cover \cite[\S4.3, p.~599]{Ueda}.
The corresponding arguments in the presence of singularities distinguish the open sets containing singular points from the other members of the cover; see \cite[proof of Lemma 4.7]{Koi17} and \cite[proof of Lemma 4.4]{KoiU24}.
For related uses in higher codimension and in other linearization arguments, see also \cite[\S4.5.1]{Koi20} and \cite[\S5.3]{Koi23}.
The following version of the cocycle estimate accommodates this distinction.

Let $Z,E,h$ be as at the beginning of this subsection. For two finite open covers
$\mathcal U=\{U_j\}_{j\in J}$ and $\mathcal U^*=\{U_j^*\}_{j\in J}$ satisfying $U_j^*\subset U_j$ and a decomposition $J=J_{\reg}\sqcup J_{\sing}$,
define a seminorm on $g=\{(U_{jk},g_{jk})\}_{j,k\in J}\in\check C^1(\mathcal U,\OO_Z(E))$ by
\[
 \norm g_{*,h}:=\max_{j\in J_{\reg},\,k\in J}\sup_{U_j\cap U_k^*}|g_{jk}|_h.
\]

\begin{lemma}\label{lem:ueda-trick}
Let $Z,E,h,\mathcal U,\mathcal U^*,J_{\reg},J_{\sing}$ be as above.
Assume that $U_k^*=U_k$ for $k\in J_{\sing}$ and that $U_k\cap U_\ell=\emptyset$ for any distinct $k,\ell\in J_{\sing}$.
For every $g\in\check Z^1(\mathcal U,\OO_Z(E))$, one has $\norm g_{\mathcal U,h}\leq2\norm g_{*,h}$.
In particular, if $g$ is a coboundary and $\norm g_{*,h}<\infty$, then there exists
$a=\{(U_j,a_j)\}_{j\in J}\in\check C^0(\mathcal U,\OO_Z(E))$ satisfying $\check\delta a=g$ and $\norm a_{\mathcal U,h}\leq2K(Z,\mathcal U,E,h)\norm g_{*,h}$, where $K(Z,\mathcal U,E,h)$ is the constant as in Lemma \ref{lem:KS}.
\end{lemma}
\begin{proof}
For $a,b\in J_{\reg}$ and $p\in U_a\cap U_b$, choose $\ell\in J$ with $p\in U_\ell^*$.
Reading $g_{ab}(p)=g_{a\ell}(p)-g_{b\ell}(p)$ in the same fiber gives $|g_{ab}(p)|_h\leq2\norm g_{*,h}$.
If a nonempty overlap has one index in $J_{\sing}$, the other lies in $J_{\reg}$; writing it as $U_j\cap U_k^*$ with $j\in J_{\reg}$ and $k\in J_{\sing}$, we estimate it directly.
The last assertion follows from Lemma~\ref{lem:KS}.
\end{proof}
\begin{figure}[htbp]
\centering
\includegraphics{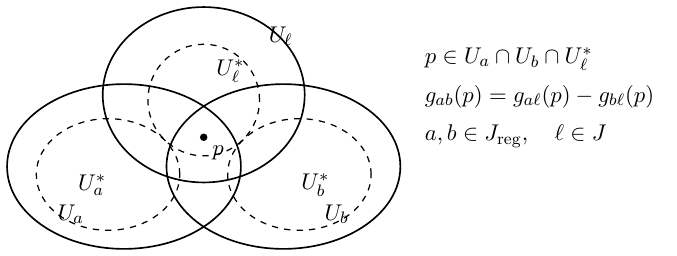}
\caption{Estimating a cocycle using a smaller cover.}
\label{fig:cocycle}
\end{figure}
\subsection{\texorpdfstring{$\mathcal P(Z)$}{P(Z)} and finite monodromy}\label{subsec:flat-general}
In this subsection, let $Z$ be a compact reduced complex space, with no assumption on an embedding or on its dimension.
For a holomorphic vector bundle $E\to Z$ of rank $r\geq1$ and an open set $U\subset Z$, consider a tuple
\[
 e=\begin{pmatrix}e^1\\e^2\\\vdots\\e^r\end{pmatrix},\qquad
 e^\lambda\in\Gamma(U,\OO_Z(E))\quad(1\leq\lambda\leq r).
\]
If its components form a basis of the fiber $E_p$ at every $p\in U$, we call $e$ a \emph{holomorphic local frame} on $U$.
We say that $E$ is \emph{unitary flat} if there are a finite open cover $\mathcal U=\{U_j\}_{j\in J}$ and holomorphic local frames $\{(U_j,e_j)\}_{j\in J}$ such that $e_j=T_{jk}e_k$ for some $T_{jk}\in\Gamma(U_{jk},\underline{\U(r)}_Z)$ on each $U_{jk}:=U_j\cap U_k$.
We call such frames \emph{flat local frames} and equip $E$ with the \emph{flat metric} for which they are orthonormal.
We use the induced flat structures on duals, tensor products, symmetric powers, and holomorphic homomorphism bundles.
A section is called \emph{locally constant} if its coefficients in flat local frames are locally constant.

\begin{lemma}\label{lem:parallel}
Let $Z$ be a compact reduced complex space and let $E\to Z$ be a unitary flat vector bundle of rank $r$.
Every global holomorphic section $s\in \Gamma(Z,\OO_Z(E))$ is locally constant in flat local frames.
\end{lemma}
\begin{proof}
Write $s=\sum_{\lambda=1}^r a_\lambda e^\lambda$ in a flat frame. Its squared norm is $u=\sum_\lambda|a_\lambda|^2$.
The structure-sheaf functions $a_\lambda$ are locally restrictions of ambient holomorphic functions, so $u$ is plurisubharmonic on $Z$.
By the maximum principle on compact complex spaces
\cite[Lemmata III.2.90--III.2.91]{ANNS}, $u$ is constant on each connected component.
On the regular locus of each local irreducible component, we have
\[
 \sqrt{-1}\,\partial\bar\partial u
 =\sqrt{-1}\sum_\lambda\partial a_\lambda\wedge
       \overline{\partial a_\lambda}=0,
\]
so every $a_\lambda$ is constant.
Since the singular locus is nowhere dense in each local irreducible component, continuity extends these values to singular points, and the values agree on intersecting local irreducible components.
On a reduced complex space, holomorphic functions are determined by their pointwise values.
Hence $a_\lambda$ is locally constant on the domain of the flat frame.
\end{proof}

\begin{corollary}\label{cor:flat-hom}
Let $Z$ be a compact reduced complex space and let $E,F\to Z$ be unitary flat vector bundles.
Every holomorphic homomorphism $E\to F$ is represented by locally constant matrices in flat local frames.
In particular, two unitary flat holomorphic vector bundles that are isomorphic as holomorphic vector bundles are also isomorphic as unitary flat holomorphic vector bundles.
\end{corollary}
\begin{proof}
Regard the homomorphism as a global holomorphic section of $E^*\otimes F$ and apply Lemma~\ref{lem:parallel}.
For an isomorphism, take the polar decomposition of its locally constant matrices.
Since the transition matrices are unitary and the polar decomposition is unique, the unitary factors are also compatible with the transitions and define a flat isomorphism.
Thus the isomorphism class of the flat structure is determined by that of the holomorphic vector bundle.
\end{proof}

Put $\mathcal P(Z):=\Image(H^1(Z,\underline{\U(1)}_Z)\to\operatorname{Pic}(Z))$, with identity element $\mathbb{I}_Z$.
By the preceding corollary, the isomorphism class of the flat structure is unique. Thus, for connected $Z$,
\[
 \mathcal P(Z)\cong\Hom(H_1(Z,\Z),\U(1)).
\]
The correspondence between complex vector bundles with locally constant transitions and monodromy uses the local contractibility of complex spaces, obtained from compatible local triangulations \cite[Theorem 2]{Lojasiewicz} (see also \cite[Theorem III.2.55]{ANNS}).
A finite triangulation of the compact complex space shows that $H_1(Z,\Z)$ is finitely generated, so the right-hand side is a compact abelian Lie group with finitely many connected components.
We give $\mathcal P(Z)$ the topology induced by this isomorphism. Its identity component is a real torus.
For a general singular curve, $\mathcal P(Z)$ need not coincide with $\operatorname{Pic}^0(Z)$.
For example, for a rational curve with one node, the former is isomorphic to $\U(1)$ and the latter to $\C^*$ (see \cite[\S2, Lemma 2.1 and Remark 2.3]{Koi17} for example).

\begin{definition}\label{def:finite-order}
Let $Z$ be a connected compact reduced complex space and let $E\to Z$ be a unitary flat vector bundle.
We say that $E$ is of \emph{finite order} if its monodromy representation has finite image.
\end{definition}

\begin{remark}\label{prop:torsion}
For a connected compact reduced complex space $Z$ and $L\in\mathcal P(Z)$, the line bundle $L$ is torsion if and only if its unitary monodromy image is finite, and the two orders agree.
Indeed, a nowhere-vanishing global section of $L^m\cong\mathbb I_Z$ is locally constant by Lemma~\ref{lem:parallel}, so the $m$-th power of the monodromy is trivial. The converse is immediate.
If the order is $m$, the transitions of flat frames can be chosen to take values in $\{t\in\C\mid t^m=1\}$.
\end{remark}

\subsection{Distances on tori and uniform Ueda-type estimates}\label{subsec:torus}
In this subsection, let $Z$ be a connected compact reduced complex space, and let $\mathcal T\subset\mathcal P(Z)$ be a closed subgroup.
By the description in the preceding subsection, $\mathcal P(Z)$ is a compact abelian Lie group with finitely many connected components.
Its closed subgroup $\mathcal T$ is also a compact abelian Lie group and is a disjoint union of finitely many real tori
\cite[Corollary 1.8, p.~3; Theorem 5.2(a), p.~98]{Sepanski}.
On the identity component, take the quotient distance induced by an inner product on the real vector space of its universal cover, and translate this distance to every other component.
Assign a fixed distance greater than the diameter of a component to points in different components.
The resulting distance $d_{\mathcal T}$ induces the natural topology and is invariant under translations and inversion
\cite[Appendix A.3]{KU19} (see also \cite[discussion preceding Theorem III.2.204]{ANNS}).
We call a distance obtained in this way a \emph{Euclidean distance} on $\mathcal T$.
We say that $L\in\mathcal T$ is \emph{Diophantine in $\mathcal T$} if, for some $c>0,\alpha>0$,
\[
 d_{\mathcal T}(\mathbb I_Z,L^\mu)\geq c\mu^{-\alpha}\qquad(\mu\in\Z_{\geq1}).
\]
This property does not depend on the choice of Euclidean distance
\cite[Definition 1.3, Appendix A.3]{KU19}.
We simply say \emph{Diophantine} when $\mathcal T=\mathcal P(Z)$.
For a locally irreducible curve $Z$, this agrees with the definition in \S\ref{sec:introduction}.

Let $\mathcal U=\{U_j\}_{j\in J}$ be a finite open cover on which every unitary flat line bundle in $\mathcal T$ admits flat trivializations.
Such a common cover exists \cite[Lemma I.7.20, Proposition II.3.81]{ANNS}.
We equip $L\in\mathcal T$ with a flat metric.
The ratio of two such metrics is locally constant in flat frames, and hence constant on connected $Z$; thus the metric is unique up to a positive constant.
We use the cochain norms of \S\ref{subsec:KS} and omit the chosen flat metric from the notation for both pointwise and cochain norms.

We first state a uniform estimate on a non-singular compact complex manifold.
The following theorem is Ueda's lemma \cite[\S4.5, Lemma 4, p.~601]{Ueda}.
For a formulation in arbitrary dimension and another proof due to Ueda, see also \cite[Lemma 8.1, \S8.3]{KU19}.
\begin{theorem}\label{thm:uniform-ueda-smooth}
Let $Y$ be a connected compact complex manifold, let $d_Y$ be a Euclidean distance on $\mathcal P(Y)$,
and let $\mathcal B=\{B_\lambda\}_{\lambda\in J'}$ be a fixed finite open cover on which every unitary flat line bundle admits flat trivializations.
There exists a constant $K=K(Y,\mathcal B,d_Y)>0$ such that, for every $L\in\mathcal P(Y)\setminus\{\mathbb I_Y\}$ and every bounded coboundary
\[
 g=\{(B_\lambda\cap B_\gamma,g_{\lambda\gamma})\}_{\lambda,\gamma\in J'}
 \in\check B^1(\mathcal B,\OO_Y(L)),
\]
one can choose $a\in\check C^0(\mathcal B,\OO_Y(L))$ satisfying
\begin{equation}\label{eq:uniform-ueda}
 \check\delta a=g,\qquad
 \norm a_{\mathcal B}\leq\frac{K}{d_Y(\mathbb I_Y,L)}\norm g_{\mathcal B}.
\end{equation}
\end{theorem}

Note that replacing the flat metric $h$ by $ch$, with $c>0$, multiplies both cochain norms in~\eqref{eq:uniform-ueda} by $\sqrt c$, so the estimate does not depend on this choice.
Note also that $L$ has no nonzero global holomorphic sections by Lemma~\ref{lem:parallel}, so the primitive $a$ in~\eqref{eq:uniform-ueda} is unique.

We transfer this estimate to a possibly singular reduced complex space by means of a surjective holomorphic map.
\begin{proposition}\label{prop:pullback-estimate}
Let $Z$ be a connected compact reduced complex space and let $p\colon Y\to Z$ be a surjective holomorphic map from a connected compact complex manifold.
Assume that, for a closed subgroup $\mathcal T\subset\mathcal P(Z)$, the map $p^*\colon \mathcal T\to\mathcal P(Y)$ is injective.
Let $\mathcal U$ be a finite open cover of $Z$ on which every unitary flat line bundle in $\mathcal T$ admits flat trivializations, and let $d_{\mathcal T}$ be a Euclidean distance on $\mathcal T$.
There exists a constant $K_{\mathcal T}=K_{\mathcal T}(Z,\mathcal U,\mathcal T,d_{\mathcal T})>0$ such that, for every $L\in\mathcal T\setminus\{\mathbb I_Z\}$ and every bounded coboundary $g\in\check B^1(\mathcal U,\OO_Z(L))$, the unique primitive $a\in\check C^0(\mathcal U,\OO_Z(L))$ of $g$ satisfies
\begin{equation}\label{eq:uniform-ueda-transfer}
 \check\delta a=g,\qquad
 \norm a_{\mathcal U}
 \leq\frac{K_{\mathcal T}}{d_{\mathcal T}(\mathbb I_Z,L)}\norm g_{\mathcal U}.
\end{equation}
\end{proposition}
\begin{proof}
Choose a Euclidean distance $d_Y$ on $\mathcal P(Y)$.
The injective map $p^*$ is an embedding of compact Lie groups.
Near the identity, use injectivity of its differential and equivalence of finite-dimensional norms; outside that neighborhood, use compactness and separation from the identity.
For some $c>0$, this gives
\[
 d_Y(\mathbb I_Y,p^*L)\geq c\,d_{\mathcal T}(\mathbb I_Z,L)\qquad(L\in\mathcal T).
\]
Choose a fixed finite Stein cover $\mathcal B=\{B_\lambda\}_{\lambda\in J'}$ of $Y$, refining $\{p^{-1}(U_j)\}_{j\in J}$, on which every unitary flat line bundle on $Y$ admits flat trivializations, and write $B_\lambda\subset p^{-1}(U_{j(\lambda)})$.
Let $K_Y:=K(Y,\mathcal B,d_Y)$ be the constant in Theorem~\ref{thm:uniform-ueda-smooth}.
Assume that $L\ne\mathbb I_Z$, and choose $b=\{(U_j,b_j)\}_{j\in J}\in\check C^0(\mathcal U,\OO_Z(L))$ with $g=\{(U_{jk},g_{jk})\}_{j,k\in J}=\check\delta b$.
Apply Theorem~\ref{thm:uniform-ueda-smooth} to the coboundary of $\{(B_\lambda,p^*b_{j(\lambda)}|_{B_\lambda})\}_{\lambda\in J'}$.
By assumption, $p^*L\ne\mathbb I_Y$, and its global holomorphic sections vanish by Lemma~\ref{lem:parallel}, so the primitive is unique.
Thus the pullback cochain itself satisfies
\[
 \max_{\lambda\in J'}\sup_{B_\lambda}|p^*b_{j(\lambda)}|
 \leq\frac{K_Y}{d_Y(\mathbb I_Y,p^*L)}\norm g_{\mathcal U}.
\]
For $x\in U_j$, choose a preimage $y\in Y$ and a set with $y\in B_\lambda$.
Then $|b_j(x)|\leq |b_{j(\lambda)}(x)|+\norm g_{\mathcal U}$, and hence
\[
 \norm b_{\mathcal U}\leq
 \left(\frac{K_Y}{c\,d_{\mathcal T}(\mathbb I_Z,L)}+1\right)\norm g_{\mathcal U}.
\]
Thus $c^{-1}K_Y+\operatorname{diam}(\mathcal T,d_{\mathcal T})$ is an admissible bound.
The optimal constant in~\eqref{eq:uniform-ueda-transfer} is therefore finite and depends only on $Z,\mathcal U,\mathcal T$, and $d_{\mathcal T}$.
\end{proof}

\begin{corollary}\label{cor:unibranch-estimate}
Let $C$ be a connected compact reduced curve that is locally irreducible at every point, and let $\mathcal U$ be a finite open cover on which every unitary flat line bundle on $C$ admits flat trivializations.
The map $p^*\colon \mathcal P(C)\to\mathcal P(\widetilde C)$ induced by the normalization $p\colon\widetilde C\to C$ is an isomorphism, and the uniform estimate \eqref{eq:uniform-ueda-transfer} holds for a Euclidean distance on $\mathcal P(C)$.
\end{corollary}
\begin{proof}
The points in the fiber of the normalization over a point of the curve correspond to the local irreducible components there.
Thus $p$ is one-to-one; being a continuous bijection from a compact space to a Hausdorff space, it is a homeomorphism.
The description by unitary character groups shows that $p^*$ is an isomorphism.
Apply Proposition~\ref{prop:pullback-estimate} to the compact Riemann surface $\widetilde C$.
\end{proof}

\begin{example}\label{ex:elliptic-cusp}
Let $C$ be a compact reduced irreducible curve whose normalization $p\colon\widetilde C\to C$ is an elliptic curve and whose only singularity is one ordinary cusp.
Its local ring at the cusp is $\C\{t^2,t^3\}\subset\C\{t\}$, and the curve is locally irreducible at every point. Hence
\[
 p^*\colon \mathcal P(C)\xrightarrow{\sim}\mathcal P(\widetilde C)=\operatorname{Pic}^0(\widetilde C)\cong\R^2/\Z^2.
\]
Under this isomorphism, the Diophantine condition defined above is equivalent to the usual simultaneous Diophantine condition on a pair of real numbers
\cite[\S1, Appendix A.3]{KU19}.
Similarly, for a non-singular curve of genus $g\geq1$, we have $\mathcal P(C)\cong\R^{2g}/\Z^{2g}$.
On these real tori, the same measure estimate as in the elliptic-curve case of \cite[Remark 1.4]{KU19} shows that almost every element with respect to Haar measure is Diophantine.
\end{example}

\begin{example}\label{ex:nodal-circle}
For a compact reduced irreducible curve $C$ whose normalization is $\mathbb P^1$ and whose only singularity is one node, we have $\mathcal P(C)\cong\U(1)$.
For the Diophantine condition and linearization in this case, see \cite[Theorem 1.4]{Koi17}.
\end{example}
\subsection{Metrics on symmetric powers and homogeneous components}\label{subsec:fischer}
In higher codimension, we treat each homogeneous term of a correction as a vector-valued homogeneous polynomial.
To make its estimate independent of unitary changes of flat frames, we fix the induced metrics on symmetric powers here.
Let $r\in\Z_{\geq1}$ and $\nu\in\Z_{\geq0}$, and let $\xi={}^t(\xi_1,\xi_2,\ldots,\xi_r)\in\C^r$.
For $\alpha=(\alpha_1,\alpha_2,\ldots,\alpha_r)\in(\Z_{\geq0})^r$, write $|\alpha|:=\sum_{\lambda=1}^r\alpha_\lambda$, $\alpha!:=\prod_{\lambda=1}^r\alpha_\lambda!$, and $\xi^\alpha:=\prod_{\lambda=1}^r\xi_\lambda^{\alpha_\lambda}$.
For a $\C^r$-valued homogeneous polynomial $P(\xi)=\sum_{|\alpha|=\nu}P_\alpha\xi^\alpha$ of degree $\nu$ ($P_\alpha\in\C^r$ for each $\alpha$), put
\[
 |P|_{\mathrm F,\nu}^2:=\sum_{|\alpha|=\nu}\frac{\alpha!}{\nu!}\norm{P_\alpha}^2.
\]
This is the flat metric given by the orthonormal frame $\{\sqrt{\nu!/\alpha!}\,e^\alpha\}_{|\alpha|=\nu}$ in \cite[Remark 2.7]{Koi20}, namely the modified Fischer norm of \cite[\S3.2]{GS}.
For $r=1$ it is the absolute value of the coefficient.
Unitary changes in the input and output preserve the induced tensor-product metric; in particular, for $T\in\U(r)$,
\[
 |T P(T^{-1}\xi)|_{\mathrm F,\nu}=|P|_{\mathrm F,\nu}.
\]
We also use such polynomials with coefficients depending holomorphically on a complex space $U$.
This means that, for every $\alpha$ with $|\alpha|=\nu$, there is a holomorphic map $P_\alpha\colon U\to\C^r$, and that
\[
 P(p;\xi)=\sum_{|\alpha|=\nu}P_\alpha(p)\xi^\alpha\qquad(p\in U).
\]
In this situation, write $\norm P_{L^\infty(U),\mathrm F,\nu}:=\sup_{p\in U}|P(p;\cdot)|_{\mathrm F,\nu}$.
We use \cite[Propositions 3.4--3.5]{GS} for product and Cauchy estimates and for convergence.
The composition estimate below uses the same modified Fischer norm and majorant method (see also \cite[\S3.3]{GS}).
We include a proof to record the form used here.

\begin{lemma}\label{lem:fischer-composition}
Let $r\in\Z_{\geq1}$ and $\mu\in\Z_{\geq0}$, and let $P$ be a $\C^r$-valued homogeneous polynomial of degree $\mu$ in the $r$ indeterminates $\xi={}^t(\xi_1,\xi_2,\ldots,\xi_r)$.
Let $H(\xi)=\sum_{\lambda\geq2}H_\lambda(\xi)$ be a formal series of $\C^r$-valued homogeneous polynomials $H_\lambda$ of degree $\lambda$, and let $\{b_\lambda\}_{\lambda\in\Z_{\geq2}}$ be a sequence of nonnegative real numbers.
Assume that $|H_\lambda|_{\mathrm F,\lambda}\leq b_\lambda$ for every $\lambda\in\Z_{\geq2}$.
For each $\nu\in\Z_{\geq0}$, the Fischer norm of the homogeneous component of degree $\nu$ in $P(\xi+H(\xi))$ is at most the coefficient of $t^\nu$ in
\[
 |P|_{\mathrm F,\mu}
 \left(t+\sum_{\lambda\geq2}b_\lambda t^\lambda\right)^\mu.
\]
The same estimate holds with supremum norms on a complex space $W$ when the coefficients depend holomorphically on $W$ and the bounds are uniform there.
\end{lemma}
\begin{proof}
The assertion is immediate for $\mu=0$, so suppose that $\mu\geq1$.
Set $E=\C^r$ with its standard Hermitian inner product.
There is a unique symmetric $\mu$-linear map $A\colon E^\mu\to E$ such that $P(\xi)=A(\xi,\xi,\ldots,\xi)$; equivalently, $A\in E\otimes S^\mu E^*$.
For the standard orthonormal basis $e_1,e_2,\ldots,e_r$, define its coefficient norm by
\[
 \norm A_{\mathrm{HS}}^2:=
 \sum_{i_1,i_2,\ldots,i_\mu=1}^{r}\norm{A(e_{i_1},e_{i_2},\ldots,e_{i_\mu})}^2.
\]
For a fixed multi-index $\alpha$ with $|\alpha|=\mu$, there are $\mu!/\alpha!$ ordered index tuples with these multiplicities, and each corresponding coefficient of $A$ is $(\alpha!/\mu!)P_\alpha$.
Consequently,
\[
 \norm A_{\mathrm{HS}}^2
 =\sum_{|\alpha|=\mu}\frac{\alpha!}{\mu!}\norm{P_\alpha}^2
 =|P|_{\mathrm F,\mu}^2.
\]
The same identity applies to each $H_\lambda$ and its symmetric coefficient tensor.

Contraction of two coefficient tensors does not increase the product of their coefficient norms.
Indeed, if $I,J$ denote the remaining index tuples and $a$ the contracted index, Cauchy--Schwarz gives
\[
 \sum_{I,J}\left|\sum_a A_{Ia}B_{aJ}\right|^2
 \leq\left(\sum_{I,a}|A_{Ia}|^2\right)
      \left(\sum_{a,J}|B_{aJ}|^2\right).
\]
Symmetrizing the remaining input indices is an average of unitary permutations, so it does not increase this norm either.

Put $H_1(\xi)=\xi$ and $b_1=1$, and expand $A(\xi+H(\xi),\xi+H(\xi),\ldots,\xi+H(\xi))$ by multilinearity.
In a term indexed by positive integers $d_1,d_2,\ldots,d_\mu$, leave an input unchanged when $d_i=1$, and contract with the coefficient tensor of $H_{d_i}$ otherwise.
The preceding estimates and symmetrization show that this term has Fischer norm at most
$|P|_{\mathrm F,\mu}\prod_{i=1}^\mu b_{d_i}$.
In particular, an unchanged input contributes $b_1=1$, not the coefficient norm $\sqrt r$ of the identity map.
The triangle inequality therefore bounds the degree-$\nu$ component by
\[
 |P|_{\mathrm F,\mu}
 \sum_{\substack{d_1+d_2+\cdots+d_\mu=\nu\\d_i\geq1}}
       \prod_{i=1}^{\mu}b_{d_i},
\]
which is the coefficient of $t^\nu$ in the stated one-variable series.
For holomorphic parameters, apply this estimate at each point of $W$ and take the supremum.
\end{proof}

For a $\C^r$-valued homogeneous polynomial $P$ of degree $\nu$, the same tensor representation gives
$\norm{P(\xi)}\leq |P|_{\mathrm F,\nu}\norm\xi^\nu$.
Hence a convergent one-variable majorant for the norms of the homogeneous components implies convergence of the original series on a common ball.
This reduction to a one-variable majorant parallels the diagonal substitution in \cite[\S4.5.2]{Koi20}.

We conclude this subsection by recording the dual characterization of the Fischer norm in the form used in \S\ref{subsec:criterion-consequences}.
\begin{lemma}\label{lem:fischer-duality}
Let $W_\nu$ be the space of $\C^r$-valued homogeneous polynomials of degree $\nu$ on $\C^r$, equipped with the Fischer norm $|\cdot|_{\mathrm F,\nu}$. For $P\in W_\nu$,
\[
 |P|_{\mathrm F,\nu}
 =\sup\bigl\{ |\ell(P)| \bigm| \ell\colon W_\nu\to\C\ \mathrm{linear},\ \norm{\ell}_{\mathrm{op}}\leq1 \bigr\},
\]
where $\norm{\ell}_{\mathrm{op}}$ is the operator norm induced by $|\cdot|_{\mathrm F,\nu}$. Consequently, for a bounded holomorphic map $a\colon U\to W_\nu$ on a reduced complex space $U$,
\[
 \norm a_{L^\infty(U),\mathrm F,\nu}
 =\sup\bigl\{ \norm{\ell\circ a}_{L^\infty(U)} \bigm| \ell\colon W_\nu\to\C\ \mathrm{linear},\ \norm{\ell}_{\mathrm{op}}\leq1 \bigr\}.
\]
\end{lemma}
\begin{proof}
The inequality $|\ell(P)|\leq |P|_{\mathrm F,\nu}$ follows from $\norm{\ell}_{\mathrm{op}}\leq1$. For $P\ne0$, equality is attained by $Q\mapsto\langle Q,P\rangle_{\mathrm F,\nu}/|P|_{\mathrm F,\nu}$, with the Fischer inner product taken to be linear in its first argument. Applying the first identity to $a(p)$ and interchanging the suprema over $p\in U$ and $\ell$ gives the second.
\end{proof}

\subsection{Small-divisor sequences and convergent majorants}\label{subsec:siegel}
Here we recall the following theorem on one-variable series.
This theorem follows from Siegel's majorant argument in \cite{Siegel}; we use the formulation given by Ueda in \cite[\S4, Lemma 5]{Ueda}.
For a proof, see also \cite[Chapter II, \S1, Theorem II.1.1]{ANNS}.
\begin{theorem}\label{thm:siegel}
Suppose that a sequence of positive numbers $\{e_\mu\}_{\mu\in\Z_{\geq1}}$ satisfies, for some $B,\alpha>0$,
\[
 e_{\nu-\mu}\leq e_\nu+e_\mu\quad(\nu>\mu\geq1),\qquad
 e_\mu^{-1}\leq B\mu^\alpha\quad(\mu\geq1).
\]
For any constants $M_0,R_0>0$, the series $A$ with nonnegative coefficients defined recursively by
\[
 A(t)=t+\sum_{\nu\geq2}A_\nu t^\nu,\qquad
 \sum_{\nu\geq2}e_{\nu-1}A_\nu t^\nu
       =\frac{M_0A(t)^2}{1-R_0A(t)}
\]
has a positive radius of convergence.
\end{theorem}

\begin{example}\label{ex:diophantine-sequence}
Let $Z$ be a connected compact reduced complex space, and let $\mathcal T\subset\mathcal P(Z)$ be a closed subgroup equipped with a Euclidean distance $d_{\mathcal T}$ as in \S\ref{subsec:torus}.
Let $L\in\mathcal T$ be Diophantine in $\mathcal T$ and let $b>0$.
Then $e_\mu:=b\,d_{\mathcal T}(\mathbb I_Z,L^\mu)$, for $\mu\in\Z_{\geq1}$, is a positive sequence satisfying the two conditions of Theorem~\ref{thm:siegel}.
The first inequality follows from invariance of the distance and the triangle inequality, and the second from the defining inequality.
\end{example}
\subsection{Common setting and covering conditions}\label{subsec:common-setting}\label{subsec:lci-setting}\label{subsec:analytic-setting}\label{subsec:hypersurface-setting}
We now collect the common conditions for treating the linearization problem of \S\ref{sec:introduction} in general dimension and codimension.
In \S\ref{sec:formal-general}, we derive linearization from these conditions under the infinite-type assumption and estimates for the correction coefficients.
Starting in \S\ref{sec:extensions}, we construct local bounded extensions and covers in the setting of the main theorems and verify the conditions.

Let $n\in\Z_{\geq2}$ and $r\in\{1,2,\ldots,n\}$.
Let $X$ be a non-singular complex manifold of pure dimension $n$, and let $Z\subset X$ be a connected compact reduced closed analytic subset of pure codimension $r$ with at most isolated singularities.
For a finite open cover $\mathcal V=\{V_j\}_{j\in J}$ of a neighborhood of $Z$, write
$U_j:=Z\cap V_j$, $\mathcal U:=\{U_j\}_{j\in J}$, $V_{jk}:=V_j\cap V_k$, and $U_{jk}:=U_j\cap U_k$.
A family $\{(V_j,s_j)\}_{j\in J}$ of tuples $s_j={}^t(s_j^1,s_j^2,\ldots,s_j^r)$ of $r$ holomorphic functions generating $\mathcal I_Z|_{V_j}$ is called a \emph{local defining system}.

\begin{condition}[Stein cover and first-order flat comparison]\label{cond:formal}
For every $j\in J$, $V_j\Subset X$ is a Stein open set and $U_j$ is connected.
For all $j,k\in J$, we have
\[
 U_j\cap U_k=\emptyset\quad\Longleftrightarrow\quad V_j\cap V_k=\emptyset.
\]
The local defining system $\{(V_j,s_j)\}_{j\in J}$ is holomorphic on a neighborhood of $\overline V_j$.
For every $j,k\in J$, there is a locally constant matrix $T_{jk}\in\underline{\U(r)}_Z(U_{jk})$ such that
\[
 T_{jk}T_{k\ell}=T_{j\ell}\quad\text{on }U_j\cap U_k\cap U_\ell,
 \qquad T_{jk}s_k-s_j\in(\mathcal I_Z^2)^{\oplus r}
\]
for all $j,k,\ell\in J$.
\end{condition}
The last condition is understood after extending the locally constant matrix $T_{jk}$ to a neighborhood of each point of $U_{jk}$.
Since the defining ideal of pure codimension $r$ is generated by $r$ elements, $Z$ in this setting is a local complete intersection.
The holomorphic vector bundle of rank $r$ corresponding to the locally free sheaf $\mathcal I_Z/\mathcal I_Z^2$ is the conormal bundle $N_{Z/X}^*$, and its dual is the normal bundle $N_{Z/X}$.
The matrices in Condition I are the transitions of the conormal frames
$e_j={}^t(s_j^1\bmod\mathcal I_Z^2,s_j^2\bmod\mathcal I_Z^2,\ldots,s_j^r\bmod\mathcal I_Z^2)$
and define unitary flat structures on both holomorphic vector bundles.
Sending products of local generators to their residue classes gives the isomorphisms
\begin{equation}\label{eq:graded-ideal}
 \mathcal I_Z/\mathcal I_Z^2\cong\OO_Z(N_{Z/X}^*),\qquad
 \mathcal I_Z^\nu/\mathcal I_Z^{\nu+1}\cong\OO_Z(S^\nu N_{Z/X}^*)\quad(\nu\in\Z_{\geq0}).
\end{equation}

Note that, by the Stein property and the Oka--Cartan fundamental theorems, the restriction map $\OO_{V_j}(V_j)\to\OO_{U_j}(U_j)$ is surjective. Note also that $\mathcal U$ is a Leray cover for the locally free coefficient sheaves used below, since finite intersections of Stein open subsets are also Stein, and locally free sheaves are coherent by Oka's coherence theorem. 

From now on, fix the data of Condition I.
Conditions II--V are additional conditions on this same cover and local defining system.

\begin{condition}[Product coordinates on the regular locus]\label{cond:ordinary}
The finite index set $J$ admits a decomposition $J=J_{\reg}\sqcup J_{\sing}$ with the following properties.
\begin{enumerate}[label=(\roman*)]
\item For $j\in J_{\reg}$, we have $U_j\subset Z_{\Reg}$, whereas for $k\in J_{\sing}$, the set $U_k$ contains a singular point.
\item For every $j\in J_{\reg}$, there exist open sets $B_j\Subset\widetilde B_j\subset\C^{n-r}$, a positive number $\varepsilon_j$, and a biholomorphism
\[
 \Psi_j\colon B_j\times\Delta_{\varepsilon_j}^{\,r}\xrightarrow{\sim}V_j.
\]
For $r<n$, write the standard coordinates on $B_j\times\Delta_{\varepsilon_j}^{\,r}$ as
\[
 z_j=\begin{pmatrix}z_j^1\\z_j^2\\\vdots\\z_j^{n-r}\end{pmatrix},\qquad
 w_j=\begin{pmatrix}w_j^1\\w_j^2\\\vdots\\w_j^r\end{pmatrix},
\]
and for $r=n$ take $B_j=\widetilde B_j=\C^0$ with the $z_j$-tuple empty.
Then $s_j\circ\Psi_j(z_j,w_j)=w_j$ and $U_j=\Psi_j(B_j\times\{0\})$.
Moreover, $\Psi_j$ extends biholomorphically to a neighborhood of $\overline B_j\times\{0\}$.
\end{enumerate}
\end{condition}
When Condition II holds, fix one such map $\Psi_j$ for each $j\in J_{\reg}$, and use $(z_j,w_j)=\Psi_j^{-1}$ as coordinates on $V_j$.
Hereafter, for a function $F$ on $V_j$, we write $F(z_j,w_j)$ for its coordinate expression $F\circ\Psi_j$; for a function $a$ on $U_j$, we write $a(z_j)$.
We use the same coordinate expressions on overlaps for functions on another open set $V_k$.
Define the holomorphic extension $\ExtOp_j\colon\OO_{U_j}(U_j)\to\OO_{V_j}(V_j)$ by
\[
 (\ExtOp_j a)(z_j,w_j):=a(z_j).
\]

\begin{condition}[Bounded holomorphic extension]\label{cond:bounded}
There is a constant $D\geq1$ such that, for every $j\in J$ and $a\in H^\infty(U_j)$, there exists $F$ satisfying
\[
 F\in H^\infty(V_j),\qquad F|_{U_j}=a,\qquad
 \norm F_{L^\infty(V_j)}\leq D\norm a_{L^\infty(U_j)}.
\]
\end{condition}
Under Condition II, $\norm{\ExtOp_j a}_{L^\infty(V_j)}=\norm a_{L^\infty(U_j)}$ for each $j\in J_{\reg}$.
Thus the extension bound required by Condition III already holds for the regular indices, with constant $1$; the additional requirement concerns $k\in J_{\sing}$.
In constructing the coefficients below, we always use $\ExtOp_j$ for extension from the regular locus.

For each $k\in J$, choose an open set $U_k^*\subset U_k$ and put $\mathcal U^*:=\{U_k^*\}_{k\in J}$.
In what follows, assume Condition II.
The next two conditions are imposed on this same $\mathcal U^*$ and the chosen coordinates.

\begin{condition}[Transverse polydiscs of fixed radius]\label{cond:cauchy}
There exists a real number $\eta$ with $0<\eta<\min_{j\in J_{\reg}}\varepsilon_j$ such that, for every $j\in J_{\reg}$ and $k\in J$,
\begin{equation}\label{eq:tube}
 \{(z_j,w_j)\in V_j\mid (z_j,0)\in U_j\cap U_k^*,\ \norm{w_j}_\infty\leq\eta\}\subset V_k.
\end{equation}
\end{condition}

\begin{condition}[Smaller cover and separation of open sets containing singular points]\label{cond:recovery}
The family $\mathcal U^*$ covers $Z$.
For every $j\in J_{\reg}$, we have $U_j^*\Subset U_j$, and for every $k\in J_{\sing}$, we have $U_k^*=U_k$.
For all $j,k\in J$,
\[
 U_j^*\cap U_k^*=\emptyset\quad\Longleftrightarrow\quad U_j\cap U_k=\emptyset.
\]
Moreover, $V_k\cap V_\ell=\emptyset$ for any distinct $k,\ell\in J_{\sing}$.
\end{condition}

\subsection{The induction for linearization and the roles of the covering conditions}\label{subsec:induction-overview}
In this subsection we outline the strategy for proving a Ueda-type linearization theorem in a simple setting, using the notation of \S\ref{subsec:common-setting}.
First consider the case in which $Z\subset X$ is non-singular and $r=1$.
Suppose that along a finite cover $\mathcal U=\{U_j\}_{j\in J}$ we have neighborhoods $V_j$ with holomorphic coordinates $(z_j,w_j)$ such that $w_j$ is a defining function of $U_j$.
The aim is to construct a local defining system satisfying $u_j=t_{jk}u_k$.
The following is an outline of Ueda's induction \cite[\S\S4.2--4.3]{Ueda}, separating the construction of formal corrections from their estimates.
For its higher-codimensional form, see also \cite[\S4.1, \S\S4.3--4.5]{Koi20}; for a related account, see \cite[\S2.3]{Koi23}.

In this non-singular set-up, for each $j\in J$ and $a\in\Gamma(U_j,\OO_Z)$, it is natural to simply use 
\[
 \widetilde a(z_j,w_j):=a(z_j)\ \left(=\ExtOp_j(a)\right)\ \in\Gamma(V_j,\OO_X)
\]
as a holomorphic extension of $a$ to $V_j$. 
In this notation, Ueda constructs the modified local defining function $u_j$ of $U_j$ in the proof of his linearization theorem \cite[Theorem 3]{Ueda} as the solution of the functional equation
\[
 w_j(p)=u_j(p)+\widetilde a_{j,2}(p)u_j(p)^2
                 +\widetilde a_{j,3}(p)u_j(p)^3+\cdots
\]
for $p$ near $U_j$ in $V_j$, by suitably constructing $\{a_{j,\mu}\}_{\mu\in\Z_{\geq2}}\subset\Gamma(U_j,\OO_Z)$ for each $j\in J$.
Here we compare coefficients formally; convergence in the sense of Lemma~\ref{lem:inverse-solutions} gives, on a possibly smaller neighborhood, the solution vanishing on $U_j$.

We illustrate the construction in degrees two and three.
For $j,k\in J$, write the transition along $U_j\cap U_k$ in the coordinates indexed by $j$ as
\[
 t_{jk}w_k=w_j+f_{jk,2}(z_j)w_j^2+f_{jk,3}(z_j)w_j^3+O(w_j^4).
\]
Put $\zeta_{kj}(z_j):=z_k(z_j,0)$, the coordinate change restricted to $U_j\cap U_k\subset Z$; the functions $f_{jk,\mu}$ are holomorphic there.
We compare two expansions of the same $t_{jk}w_k$.
In degree two, the transition and the inverse equation on $V_j$ give
\[
 t_{jk}w_k=u_j+\bigl(a_{j,2}+f_{jk,2}\bigr)(z_j)u_j^2+O(u_j^3).
\]
On the other hand, the inverse equation on $V_k$ gives
\[
 t_{jk}w_k=t_{jk}u_k+t_{jk}^{-1}a_{k,2}\bigl(\zeta_{kj}(z_j)\bigr)u_j^2+O(u_j^3).
\]
Here we used the first-order comparison $u_k=t_{jk}^{-1}u_j+O(u_j^2)$ only in the nonlinear terms. 
In the following \Cech{} equations, we read coefficient functions as sections in the induced flat frames of the indicated tensor powers of $N_{Z/X}$.
Comparing the two expansions, we see that removing the quadratic discrepancy amounts to finding a cochain
$\{(U_j,a_{j,2})\}_{j\in J}\in\check C^0(\mathcal U,\OO_Z(N_{Z/X}^{-1}))$
whose coboundary is
$\{(U_{jk},f_{jk,2})\}_{j,k\in J}\in\check C^1(\mathcal U,\OO_Z(N_{Z/X}^{-1}))$, that is,
\[
 \check\delta\bigl(\{(U_j,a_{j,2})\}_{j\in J}\bigr)
   =\{(U_{jk},f_{jk,2})\}_{j,k\in J}.
\]

Suppose that a cochain $\{(U_j,a_{j,2})\}_{j\in J}$
satisfying this equation can be chosen, and fix one such choice.
The preceding comparison then gives
$u_k=t_{jk}^{-1}u_j+O(u_j^3)$.

Keeping these quadratic coefficients fixed, we prepare the comparison
in degree three by expressing the same extension $\widetilde a_{k,2}$
in the $j$-coordinates:
\[
 \widetilde a_{k,2}(z_j,w_j)
  =a_{k,2}\bigl(\zeta_{kj}(z_j)\bigr)+b_{jk}(z_j)w_j+O(w_j^2),
\]
where
\[
 b_{jk}(z_j):=\frac{\partial\widetilde a_{k,2}}{\partial w_j}(z_j,0).
\]
Thus $b_{jk}$ is determined by the already chosen quadratic correction; it is not a new unknown coefficient.
Repeating the same comparison through degree three, the transition and the inverse equation on $V_j$ give
\[
\begin{aligned}
 t_{jk}w_k={}&u_j+\bigl(a_{j,2}+f_{jk,2}\bigr)(z_j)u_j^2\\
 &+\bigl(a_{j,3}+f_{jk,3}+2f_{jk,2}a_{j,2}\bigr)(z_j)u_j^3+O(u_j^4),
\end{aligned}
\]
whereas the inverse equation on $V_k$ gives
\[
\begin{aligned}
 t_{jk}w_k={}&t_{jk}u_k+t_{jk}^{-1}a_{k,2}\bigl(\zeta_{kj}(z_j)\bigr)u_j^2\\
 &+\bigl(t_{jk}^{-2}a_{k,3}\circ\zeta_{kj}+t_{jk}^{-1}b_{jk}\bigr)(z_j)u_j^3+O(u_j^4).
\end{aligned}
\]
For an independent variable $\xi\in\C$, the two cubic contributions from the already chosen data are therefore
\[
 H^{\mathrm{trans}}_{jk,3}(z_j;\xi)
  :=\bigl(f_{jk,3}+2f_{jk,2}a_{j,2}\bigr)(z_j)\xi^3
\]
and
\[
 H^{\mathrm{base}}_{jk,3}(z_j;\xi):=t_{jk}^{-1}b_{jk}(z_j)\xi^3.
\]
Comparing the cubic terms in the two expansions, we see that the cubic discrepancy vanishes precisely when
\[
 \bigl(t_{jk}^{-2}a_{k,3}\circ\zeta_{kj}-a_{j,3}\bigr)\xi^3
   =H^{\mathrm{trans}}_{jk,3}-H^{\mathrm{base}}_{jk,3},
\]
or, equivalently,
\[
 t_{jk}^{-2}a_{k,3}\circ\zeta_{kj}-a_{j,3}
   =f_{jk,3}+2f_{jk,2}a_{j,2}-t_{jk}^{-1}b_{jk}.
\]
Thus the cubic coefficients $\{(U_j,a_{j,3})\}_{j\in J}\in\check C^0(\mathcal U,\OO_Z(N_{Z/X}^{-2}))$ must be chosen to solve the \Cech{} equation in $\check C^1(\mathcal U,\OO_Z(N_{Z/X}^{-2}))$
\[
 \check\delta\bigl(\{(U_j,a_{j,3})\}_{j\in J}\bigr)
   =\bigl\{\bigl(U_{jk},f_{jk,3}+2f_{jk,2}a_{j,2}-t_{jk}^{-1}b_{jk}\bigr)\bigr\}_{j,k\in J}.
\]
Note that the term $H^{\mathrm{base}}_{jk,3}$ occurs because the base coordinate $z_k$ also varies in the $w_j$-direction, even though $\widetilde a_{k,2}$ is independent of $w_k$.

For general $r$ and $|\alpha|=\mu\geq2$ with non-singular $Z$, the same strategy works as in \cite[\S4]{Koi20}.
We similarly construct suitable $a_{j,\alpha}\in\Gamma(U_j,\OO_Z^{\oplus r})$ inductively from the initial local defining system $\{(V_j,s_j)\}_{j\in J}$ in the previous subsection, extend them componentwise to
$\widetilde a_{j,\alpha}\in\Gamma(V_j,\OO_X^{\oplus r})$, and collect the expressions, using an independent transverse variable $\xi\in\C^r$, as
\[
 F_{j,\mu}(p;\xi):=\sum_{|\alpha|=\mu}\widetilde a_{j,\alpha}(p)\xi^\alpha,
 \qquad
 s_j(p)=u_j(p)+\sum_{\mu\geq2}F_{j,\mu}(p;u_j(p)).
\]
Here $p$ is a point of the neighborhood at which the coefficients are evaluated; $u_j(p)$ is substituted into the second argument.
For $r=1$, we have $F_{j,\mu}(p;\xi)=\widetilde a_{j,\mu}(p)\xi^\mu$.

At each degree, we compute the next discrepancy from the lower-degree coefficients already chosen, and solve the coboundary equation on $Z$ with an estimate.
We then extend those same coefficients to the neighborhood and use the extensions to compute the next discrepancy.
To continue this induction from arbitrary lower-degree corrections satisfying the estimates under the infinite-type assumption, the vanishing of the Ueda class must be independent of the choice of local defining system.
This is verified in \S\ref{subsec:formal}.

\begin{figure}[htbp]
\centering
\includegraphics{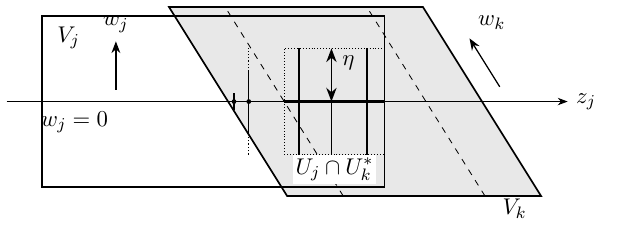}
\caption{Transverse discs over $U_j\cap U_k^*$.}
\label{fig:induction-overlap}
\end{figure}

A common positive transverse radius is needed for Cauchy estimates of the Taylor coefficients of the extended coefficients.
We therefore choose smaller sets $U_k^*\Subset U_k\subset Z$ and first estimate on $U_j\cap U_k^*$.
As we approach the boundary of $U_k$, the transverse discs in the $j$-coordinates with a fixed radius need not remain inside $V_k$
(Figure~\ref{fig:induction-overlap}).
We recover estimates on all overlaps from those on the smaller overlaps by applying Lemma~\ref{lem:ueda-trick} to the cocycle of the full discrepancy.

When $Z$ has isolated singularities, we need to construct extensions as in Condition III.
For the curves in the main theorems, these extensions are constructed in \S\ref{sec:extensions}.
For $k\in J_{\sing}$ we take $U_k^*=U_k$; consequently, a fixed radius must be available on the whole of $U_j\cap U_k$ for the ordered pair $j\in J_{\reg}$, $k\in J_{\sing}$.
If we also shrank $U_k^*$ relatively compactly, the estimate on $U_j\cap(U_k\setminus U_k^*)$ would not follow from this one-sided recovery of estimates alone.
For overlaps between open sets on the regular locus, the smaller cover recovers the estimates; open sets containing distinct singular points do not intersect.
Thus obtaining uniform discs even near the boundary of the neighborhood $V_k$ of a singular point is the key to the covering construction in the latter part of the paper.
After the initial choice and shrinking of the covers, the input and output domains of extension and the Cauchy radius remain fixed throughout all degrees of the induction.

\section{Ueda classes and linearization}\label{sec:formal-general}\label{sec:conditions}
\subsection{Type and Ueda classes}\label{subsec:formal}
In this subsection, let $X$ be a non-singular complex manifold of pure dimension $n$ and let $Z\subset X$ be a connected compact reduced local complete intersection of pure codimension $r$.
In the setting of \S\ref{subsec:common-setting}, fix a cover, a local defining system, and flat frames satisfying Condition~\ref{cond:formal}.
For a non-singular curve, the construction and comparison go back to \cite[\S2]{Ueda}.
We use the higher-codimensional coefficient description of \cite[\S3]{Koi20} and adapt the comparison in \cite[Lemma 3.6]{Koi20} to the present reduced local complete intersection setting.

\begin{definition}\label{def:type}
Let $X$ be a complex manifold and let $Z\subset X$ be a connected compact reduced local complete intersection of pure codimension $r$.
For $\mu\in\Z_{\geq1}$, a local defining system $\{(V_j,s_j)\}_{j\in J}$ as in Condition~\ref{cond:formal} is said to be of \emph{type $\mu$} if
\[
 T_{jk}s_k-s_j\in(\mathcal I_Z^{\mu+1})^{\oplus r}
\]
holds as germs along $Z$.
We say that $(Z,X)$ is of \emph{infinite type} if, with the same flat structure, a local defining system of type $\mu$ exists for every $\mu\in\Z_{\geq1}$.
Refinement of the cover and shrinking of the neighborhood are allowed.
\end{definition}

A local defining system satisfying Condition~\ref{cond:formal} is of type $1$.
We ask whether its defining functions can be successively replaced so as to increase the type from $\mu$ to $\mu+1$.

We first describe this step using infinitesimal neighborhoods, following the obstruction-theoretic approach of \cite{Neeman} and the line-bundle formulation in \cite[\S\S3.1--3.2]{FPLB}.
For the inclusion $i\colon Z\hookrightarrow X$ and $\mu\in\Z_{\geq0}$, write
\[
 Z_\mu:=\bigl(Z,i^{-1}(\OO_X/\mathcal I_Z^{\mu+1})\bigr),\qquad
 Z_\infty:=\Bigl(Z,\varprojlim_\mu i^{-1}(\OO_X/\mathcal I_Z^{\mu+1})\Bigr).
\]
In what follows, quotients of powers of $\mathcal I_Z$ are regarded as sheaves on $Z$ by means of $i^{-1}$.
By \L{}ojasiewicz's triangulation theorem, $X$ admits a locally finite CW structure for which $Z$ is a subcomplex
\cite[Theorem 2]{Lojasiewicz}.
Hence there are arbitrarily small open neighborhoods $W$ admitting $Z$ as a deformation retract; see also \cite[Theorem III.2.55, Remark III.2.56, Chapter I, \S7.3]{ANNS}.
The inclusion $Z\hookrightarrow W$ induces a bijection
\[
 H^1(W,\underline{\U(r)}_W)\xrightarrow{\sim}
 H^1(Z,\underline{\U(r)}_Z).
\]
Here $H^1$ denotes the pointed set of non-abelian \Cech{} cohomology, and this bijection follows from the classification of flat principal $\U(r)$-bundles by monodromy
\cite[Lemma I.7.31]{ANNS}.
Thus the fixed flat structure on $N_{Z/X}$ extends to a unitary flat holomorphic vector bundle $\widetilde{N_{Z/X}}$ on $W$, uniquely up to flat isomorphism
(see also \cite[Example II.3.117, Chapter IV, \S8.1]{ANNS}).
For each $\nu\in\Z_{\geq0}$, restriction to $Z_\nu$ is understood as holomorphic pullback, and we write its sheaf of sections as $\OO_{Z_\nu}\bigl(\widetilde{N_{Z/X}}|_{Z_\nu}\bigr)$.
Using the inclusion $i_W\colon Z\hookrightarrow W$, this is the tensor product of $i_W^{-1}\OO_W(\widetilde{N_{Z/X}})$ and $\OO_{Z_\nu}$ over $i_W^{-1}\OO_W$; it is a locally free $\OO_{Z_\nu}$-module of rank $r$.
After refining the cover and shrinking the neighborhoods as necessary, choose the flat frames of the extension to agree with the prescribed frames on $Z$.
Fix $\mu\in\Z_{\geq1}$ and a local defining system $\{(V_j,s_j)\}_{j\in J}$ of type $\mu$.
Tensoring the restriction sequence from $Z_{\mu+1}$ to $Z_\mu$ with the locally free sheaf $\OO_{Z_{\mu+1}}(\widetilde{N_{Z/X}}|_{Z_{\mu+1}})$ over $\OO_{Z_{\mu+1}}$ preserves exactness.
Its kernel is annihilated by $\mathcal I_Z$ and is identified by~\eqref{eq:graded-ideal}, giving
\begin{equation}\label{eq:obstruction-sequence}
 0\to\OO_Z(N_{Z/X}\otimes S^{\mu+1}N_{Z/X}^*)
 \to\OO_{Z_{\mu+1}}\bigl(\widetilde{N_{Z/X}}|_{Z_{\mu+1}}\bigr)
 \to\OO_{Z_\mu}\bigl(\widetilde{N_{Z/X}}|_{Z_\mu}\bigr)\to0.
\end{equation}

The fixed local defining system gives a global section
\[
 \sigma_\mu\in\Gamma\!\left(Z,\OO_{Z_\mu}
       \bigl(\widetilde{N_{Z/X}}|_{Z_\mu}\bigr)\right)
\]
represented in the local frames by $s_j\bmod\mathcal I_Z^{\mu+1}$.
The image of $\sigma_\mu$ under the connecting homomorphism in the long exact cohomology sequence induced by~\eqref{eq:obstruction-sequence},
\[
 \Gamma\!\left(Z,\OO_{Z_\mu}\bigl(\widetilde{N_{Z/X}}|_{Z_\mu}\bigr)\right)
 \longrightarrow H^1\!\left(Z,\OO_Z(N_{Z/X}\otimes S^{\mu+1}N_{Z/X}^*)\right),
\]
is the obstruction to lifting $\sigma_\mu$ to a section in $\Gamma(Z,\OO_{Z_{\mu+1}}(\widetilde{N_{Z/X}}|_{Z_{\mu+1}}))$.
We denote this image by $u_\mu(Z,X;\{(V_j,s_j)\}_{j\in J})$ and call it the \emph{$\mu$-th Ueda class} of the local defining system.
For the general lifting method, see also \cite[Chapter IV, \S8.2, Proposition IV.8.1]{ANNS}.

The \Cech{} construction of the connecting homomorphism gives the following coefficient description.
Put $e_{j,\lambda}:=s_j^\lambda\bmod\mathcal I_Z^2$.
The identification of $\mathcal I_Z^{\mu+1}/\mathcal I_Z^{\mu+2}$ in~\eqref{eq:graded-ideal} gives unique holomorphic coefficients $b_{jk,\alpha}^\lambda$ on $U_{jk}$ such that
\[
 T_{jk}s_k-s_j\equiv
 \sum_{|\alpha|=\mu+1}
 \begin{pmatrix}b_{jk,\alpha}^1\\b_{jk,\alpha}^2\\\vdots\\b_{jk,\alpha}^r\end{pmatrix}s_j^\alpha
 \pmod{(\mathcal I_Z^{\mu+2})^{\oplus r}},
\]
where $s_j^\alpha:=\prod_{\lambda=1}^r(s_j^\lambda)^{\alpha_\lambda}$.
The congruence is read using arbitrary holomorphic extensions of the coefficients; its principal part does not depend on these extensions.
Taking $s_j\bmod\mathcal I_Z^{\mu+2}$ as local lifts of $\sigma_\mu$, we obtain
\[
 u_\mu(Z,X;\{(V_j,s_j)\}_{j\in J})
 =\left[\left\{\left(U_{jk},
 \sum_{\lambda=1}^r\sum_{|\alpha|=\mu+1}
 b_{jk,\alpha}^\lambda e_{j,\lambda}^*\otimes e_j^\alpha
 \right)\right\}_{j,k\in J}\right],
\]
where $e_{j,\lambda}^*$ denotes the frame dual to $e_{j,\lambda}$.
In codimension $1$, the coefficient sheaf in degree $\nu=\mu+1$ is $\OO_Z(N_{Z/X}^{-\mu})$, and the $\mu$-th Ueda class belongs to $H^1(Z,\OO_Z(N_{Z/X}^{-\mu}))$.
It corresponds to the line-bundle obstruction of \cite[\S3.2, Remark 3.3]{FPLB} for $\mathcal I=\mathcal I_Z$ and $L=[Z]\otimes\widetilde{N_{Z/X}}^{-1}$.

The vanishing of $u_\mu(Z,X;\{(V_j,s_j)\}_{j\in J})$ is equivalent to the existence of corrections in $(\mathcal I_Z^{\mu+1})^{\oplus r}$ producing a local defining system of type $\mu+1$.
Indeed, if the class vanishes, choose a primitive
$P=\{(U_j,P_j)\}_{j\in J}\in\check C^0(\mathcal U,\OO_Z(N_{Z/X}\otimes S^{\mu+1}N_{Z/X}^*))$
of the displayed cocycle on the same Leray cover.
Since $V_j$ is Stein by Condition I, the Oka--Cartan fundamental theorems give holomorphic extensions of the coefficients of each $P_j$ to $V_j$.
Denote the resulting homogeneous polynomial by $\widetilde P_j$ and put $s'_j=s_j-\widetilde P_j(s_j)$.
The degree-$(\mu+1)$ discrepancy is then zero.
Locally, $s'_j=(\mathbb I_r+\mathsf B_j)s_j$ for a holomorphic map $\mathsf B_j\colon V_j\to\C^{r\times r}$ with $\mathsf B_j|_{U_j}=0$.
After shrinking $V_j$ around $U_j$, the matrix $\mathbb I_r+\mathsf B_j$ is invertible, so the defining ideal is unchanged.
The converse follows by comparing the principal parts of the correction.

The lifting construction for a fixed section does not by itself establish independence of the lower-order local defining system.
The following comparison supplies the independence of vanishing needed here.

\begin{proposition}\label{prop:well-defined}
Let $X$ be a complex manifold and let $Z\subset X$ be a connected compact reduced local complete intersection of pure codimension $r$ with unitary flat normal bundle.
For $\mu\in\Z_{\geq1}$, let $\{(V_j,s_j)\}_{j\in J}$ and $\{(\widehat V_k,\widehat s_k)\}_{k\in\widehat J}$ be local defining systems of type $\mu$ as in Condition~\ref{cond:formal}.
Then $u_\mu(Z,X;\{(V_j,s_j)\}_{j\in J})=0$ if and only if
$u_\mu(Z,X;\{(\widehat V_k,\widehat s_k)\}_{k\in\widehat J})=0$.
\end{proposition}
\begin{proof}
Passing to a common Stein refinement and shrinking the neighborhoods, we may take $\widehat V_j=V_j$ with the same index set $J$.
Modulo $\mathcal I_Z^2$, the two systems induce flat frames of the conormal bundle.
By Corollary~\ref{cor:flat-hom}, their comparison matrices are locally constant with values in $\GL(r,\C)$.
The induced isomorphisms of the coefficient sheaves preserve vanishing, so after these linear changes it suffices to compare the classes when
\[
 \widehat s_j\equiv s_j\pmod{(\mathcal I_Z^2)^{\oplus r}}\qquad(j\in J).
\]

We follow \cite[Lemma 3.6]{Koi20}, using~\eqref{eq:graded-ideal} to identify the degree-$\nu$ classes with sections of $S^\nu N_{Z/X}^*$ instead of assuming transverse coordinates at singular points.
Suppose that, for an integer $\nu$ with $2\leq\nu\leq\mu$, the difference $\widehat s_j-s_j$ vanishes in all degrees less than $\nu$.
Since both systems are of type $\mu$, $T_{jk}(\widehat s_k-s_k)-(\widehat s_j-s_j)$ belongs to $(\mathcal I_Z^{\mu+1})^{\oplus r}$.
Thus the degree-$\nu$ principal parts of the differences glue to a global holomorphic section of $N_{Z/X}\otimes S^\nu N_{Z/X}^*$.
This holomorphic vector bundle is unitary flat, so Lemma~\ref{lem:parallel} shows that the coefficients are locally constant.
Writing $Q_j^{(\nu)}(\xi)$, $\xi\in\C^r$, for the corresponding homogeneous vector polynomials, we have
\[
 Q_j^{(\nu)}(T_{jk}\xi)=T_{jk}Q_k^{(\nu)}(\xi).
\]
On a suitable refinement, extend their coefficients as constants and subtract $Q_j^{(\nu)}(s_j)$ from $\widehat s_j$.
This eliminates the difference in degree $\nu$ without changing the defining ideal.
Its contribution to the transition satisfies
\[
 T_{jk}Q_k^{(\nu)}(s_k)-Q_j^{(\nu)}(s_j)
 =Q_j^{(\nu)}(T_{jk}s_k)-Q_j^{(\nu)}(s_j)
 \in(\mathcal I_Z^{\mu+\nu})^{\oplus r}
 \subset(\mathcal I_Z^{\mu+2})^{\oplus r}
\]
and hence does not change the $\mu$-th cocycle.
Repeating this for $\nu$ from $2$ to $\mu$ makes the difference of the two systems belong to $(\mathcal I_Z^{\mu+1})^{\oplus r}$.
If $P=\{(U_j,P_j)\}_{j\in J}$ is the family of its principal parts, the difference of the two cocycles is $\check\delta\{(U_j,P_j)\}_{j\in J}$, so their Ueda classes agree (for $\mu=1$, only this last comparison is needed).
\end{proof}

We henceforth write
$u_\mu(Z,X):=u_\mu(Z,X;\{(V_j,s_j)\}_{j\in J})$
using any local defining system of type $\mu$, when discussing vanishing or nonvanishing.
Proposition~\ref{prop:well-defined} ensures that these vanishing statements are independent of the choice; classes in different flat frames are compared through the induced isomorphisms.
Define $\operatorname{type}(Z,X)$ to be the first $\mu\in\Z_{\geq1}$ for which $u_\mu(Z,X)\ne0$, or $\infty$ if the construction can be continued to every degree.
Thus this value and the infinite-type property depend only on the pair $(Z,X)$.

\begin{remark}\label{rem:formal-line-bundle}
Let $S$ be a non-singular complex surface and let $C\subset S$ be a connected compact reduced curve with $N_{C/S}\in\mathcal P(C)$.
The formal triviality stated in the introduction is equivalent to infinite type in Definition~\ref{def:type}.
Indeed, for a local defining system of type $\mu$, we have $s_j/(t_{jk}s_k)\equiv1\pmod{\mathcal I_C^\mu}$, so $[C]\otimes\widetilde{N_{C/S}}^{-1}$ is trivial on $C_{\mu-1}$.
If the pair is of infinite type in the sense of Definition~\ref{def:type}, the one-step correction above and Proposition~\ref{prop:well-defined} allow us to choose these trivializations compatibly by successively adding corrections of degree $\mu+1$, giving a trivialization on $C_\infty$.
Conversely, normalize a trivialization on $C_\infty$ by a constant factor so that it agrees with the prescribed first-order comparison on $C$.
Truncate the resulting formal local defining functions at finite order and lift their coefficients holomorphically by the Oka--Cartan fundamental theorems on the Stein sets of Condition I.
This gives a system of type $\mu$ for each $\mu$.
\end{remark}

\subsection{A Ueda-type linearization criterion in general codimension}\label{subsec:general-criterion}\label{subsec:degree-cost}\label{subsec:ueda-trick}\label{subsec:majorant}
Let $X$ be a non-singular complex manifold of pure dimension $n$, and let $Z\subset X$ be the connected compact reduced local complete intersection of pure codimension $r$ in \S\ref{subsec:common-setting}.
For a pair of infinite type, Proposition~\ref{prop:well-defined} gives the vanishing needed to construct a convergent inverse transformation, following the induction in \S\ref{subsec:induction-overview}.
Our goal is the criterion below.
Fix the data of Conditions I--V.
For every $\nu\in\Z_{\geq2}$, equip $N_{Z/X}\otimes S^\nu N_{Z/X}^*$ with the induced flat metric $h_\nu$, or equivalently the Fischer norm of \S\ref{subsec:fischer}, and let
\[
 K_\nu:=K(Z,\mathcal U,N_{Z/X}\otimes S^\nu N_{Z/X}^*,h_\nu)
\]
be the constant supplied by Lemma~\ref{lem:KS}.
For each $\nu\in\Z_{\geq2}$, fix $D_\nu>0$ such that, for every $j\in J$ and every degree-$\nu$ homogeneous $\C^r$-valued polynomial $a$ with bounded holomorphic coefficients on $U_j$, there is a polynomial $\widetilde a$ whose coefficients extend those of $a$ holomorphically to $V_j$ and satisfy
$\widetilde a|_{U_j}=a$ and
$\norm{\widetilde a}_{L^\infty(V_j),\mathrm F,\nu}\leq D_\nu\norm{a}_{L^\infty(U_j),\mathrm F,\nu}$.
Such a constant exists by Condition III and the finite dimension of the coefficient space; it is chosen uniformly in $j$ and $a$.
Let $D$ be the constant in Condition III.
Extending the finitely many orthonormal components separately allows us, for example, to choose $D_\nu\leq D\sqrt{r\binom{\nu+r-1}{r-1}}$.
For $j\in J_{\reg}$, use the extension in Condition II.

\begin{theorem}\label{thm:criterion}
Let $X$ be a non-singular complex manifold of pure dimension $n\geq2$, and let $Z\subset X$ be a connected compact reduced local complete intersection of pure codimension $r\in \{1, 2, \dots, n\}$ with at most isolated singularities.
Assume that $(Z,X)$ admits a cover and a local defining system $\{(V_j,s_j)\}_{j\in J}$ satisfying Conditions I--V of \S\ref{subsec:common-setting}.
Fix such data and let $K_\nu$ and $D_\nu$ be the associated constants defined above.
Assume that $N_{Z/X}$ is unitary flat and that $(Z,X)$ is of infinite type.
Suppose further that there exists a sequence $\{e_\mu\}_{\mu\in\Z_{\geq1}}$ of positive numbers satisfying the two inequalities in Theorem~\ref{thm:siegel}, such that
\[
 2K_\nu D_\nu\leq\frac{1}{e_{\nu-1}}\qquad(\nu\in\Z_{\geq2}).
\]
Then, after restricting the neighborhood, a local defining system $\{(V_j',u_j)\}_{j\in J}$ can be chosen satisfying
\[
 u_j=T_{jk}u_k,\qquad u_j-s_j\in(\mathcal I_Z^2)^{\oplus r}.
\]
\end{theorem}
The remainder of this subsection is devoted to the proof of Theorem~\ref{thm:criterion}.
As in \S\ref{subsec:induction-overview}, we construct the desired local defining system through an inverse transformation.
For $j\in J$ and $\mu\in\Z_{\geq2}$, let $F_{j,\mu}(p;\xi)$ be a degree-$\mu$ homogeneous vector polynomial in $\xi\in\C^r$ with bounded holomorphic coefficients on the fixed set $V_j$.
We seek local solutions $u_j$ that vanish on $U_j$ and satisfy
\begin{equation}\label{eq:inverse-equation}
 s_j(p)=u_j(p)+\sum_{\mu\geq2}F_{j,\mu}(p;u_j(p)).
\end{equation}
We will choose the coefficients $F_{j,\mu}$ successively in $\mu$ so that the resulting solutions $u_j$ form the required linear local defining system.
For every $j\in J_{\reg}$, the coefficients we choose depend only on $z_j$; in this case we also write $F_{j,\mu}(z_j;\xi)$.
The following lemma gives these solutions and their dependence on finitely many coefficients.

\begin{lemma}\label{lem:inverse-solutions}
For the local defining system $\{(V_j,s_j)\}_{j\in J}$ in~\eqref{eq:inverse-equation}, let $F_{j,\mu}(p;\xi)$, for $j\in J$ and $\mu\in\Z_{\geq2}$, be a degree-$\mu$ homogeneous vector polynomial in $\xi\in\C^r$ with bounded holomorphic coefficients on $V_j$.
Suppose that the power series in $t$
\begin{equation}\label{eq:inverse-norm-series}
 t+\sum_{\mu\geq2}
 \left(\max_{j\in J}\norm{F_{j,\mu}}_{L^\infty(V_j),\mathrm F,\mu}\right)t^\mu
\end{equation}
has positive radius of convergence.
Then there are neighborhoods $V_j'\subset V_j$ of $U_j$ and a local defining system $\{(V_j',u_j)\}_{j\in J}$ satisfying~\eqref{eq:inverse-equation}, $u_j|_{U_j}=0$, and $u_j-s_j\in(\mathcal I_Z^2)^{\oplus r}$.
The solution $u_j$ vanishing on $U_j$ is unique as a germ along $U_j$.
For every $\nu\in\Z_{\geq1}$, its $\nu$-jet along $U_j$ depends only on the coefficients $F_{j,\mu}$ with $2\leq\mu\leq\nu$.
\end{lemma}

\begin{proof}
By the Fischer estimate, $\xi+\sum_{\mu\geq2}F_{j,\mu}(p;\xi)$ converges on a common ball in $\xi$, uniformly for $p\in V_j$.
Choose $\tau>0$ sufficiently small that it is less than the convergence radius in~\eqref{eq:inverse-norm-series} and
\[
 \sum_{\mu\geq2}\mu
 \left(\max_{j\in J}\norm{F_{j,\mu}}_{L^\infty(V_j),\mathrm F,\mu}\right)
 \tau^{\mu-1}<\frac12.
\]
Then the derivative of the nonlinear part has operator norm less than $1/2$ on $\norm\xi<\tau$.
Consider the holomorphic map
$G_j\colon V_j\times\{\xi\in\C^r\mid \norm\xi<\tau\}\longrightarrow\C^r$ defined by
\[
 G_j(p,\xi):=\xi+\sum_{\mu\geq2}F_{j,\mu}(p;\xi)-s_j(p).
\]
For every $p_0\in U_j$, we have $G_j(p_0,0)=0$ and
$\frac{\partial G_j}{\partial\xi}(p_0,0)=\mathbb I_r$.
The holomorphic implicit function theorem at $(p_0,0)$ gives a local solution of $G_j(p,u_j(p))=0$ with $u_j(p_0)=0$.
For fixed $p$ and $\xi,\xi'\in\C^r$ with $\norm\xi,\norm{\xi'}<\tau$, integration of the derivative of the nonlinear part along the line segment from $\xi'$ to $\xi$ gives
\[
 \norm{G_j(p,\xi)-G_j(p,\xi')-(\xi-\xi')}
 \leq\frac12\norm{\xi-\xi'}.
\]
It follows that $\norm{G_j(p,\xi)-G_j(p,\xi')}\geq\frac12\norm{\xi-\xi'}$, so $G_j(p,\cdot)$ has at most one zero in this ball.
The local solutions therefore glue to holomorphic functions $u_j$ on neighborhoods $V_j'\subset V_j$ of $U_j$, satisfying $u_j|_{U_j}=0$ and~\eqref{eq:inverse-equation}.
We can write $s_j=(\mathbb I_r+\mathsf B_j)u_j$ for a holomorphic map $\mathsf B_j\colon V'_j\to\C^{r\times r}$ with $\mathsf B_j|_{U_j}=0$.
After restricting $V_j'$, the matrix $\mathbb I_r+\mathsf B_j$ is invertible, so $u_j$ generates $\mathcal I_Z$ and $u_j-s_j\in(\mathcal I_Z^2)^{\oplus r}$.

For every $\nu\in\Z_{\geq1}$, reduction of~\eqref{eq:inverse-equation} modulo $(\mathcal I_Z^{\nu+1})^{\oplus r}$ gives
\[
 s_j\equiv u_j+\sum_{\mu=2}^{\nu}F_{j,\mu}(p;u_j)
       \pmod{(\mathcal I_Z^{\nu+1})^{\oplus r}}.
\]
For $p\in U_j$, on $r$-tuples in the nilpotent ideal of $\OO_{X,p}/\mathcal I_{Z,p}^{\nu+1}$, the map with linear part the identity in this equation has a unique inverse, obtained successively in each degree.
Thus the $\nu$-jet of the solution vanishing on $U_j$ depends only on the coefficients $F_{j,\mu}$ with $2\leq\mu\leq\nu$.
\end{proof}

\begin{proof}[Proof of Theorem~\ref{thm:criterion}]
Let $\eta$ be the transverse radius in Condition IV.
Choose $R\geq\max\{1,\sqrt r/\eta\}$.
For $j\in J_{\reg}$ and $k\in J$, put $f_{jk}(z_j,w_j):=T_{jk}s_k(z_j,w_j)-w_j$.
These fixed transition functions are uniformly bounded on the transverse polydiscs of Condition IV; choose a common bound $M>0$.
Put $M_0=MR^2+R$ and $R_0=R$, and define the nonnegative coefficients $A_\mu$ by
\[
 A(t)=t+\sum_{\mu\geq2}A_\mu t^\mu,\qquad
 \sum_{\mu\geq2}e_{\mu-1}A_\mu t^\mu
   =\frac{M_0A(t)^2}{1-R_0A(t)}.
\]
The coefficient determining $A_\mu$ on the right depends only on coefficients of lower degree.
Theorem~\ref{thm:siegel} shows that $A$ has positive radius of convergence.

We construct the coefficients in~\eqref{eq:inverse-equation} inductively in their degree, preserving the coefficients already chosen.
For this purpose, we establish the following assertion for every $\nu\in\Z_{\geq1}$.

\medskip\noindent({\bf Assertion})$_\nu$.
The homogeneous polynomials $F_{j,\mu}$, for $j\in J$ and $2\leq\mu\leq\nu$, can be chosen successively, without changing those of lower degree, with bounded holomorphic coefficients on $V_j$, so that
\[
 \max_{j\in J}\norm{F_{j,\mu}}_{L^\infty(V_j),\mathrm F,\mu}
 \leq A_\mu\qquad(2\leq\mu\leq\nu).
\]
For $j\in J_{\reg}$ these coefficients depend only on $z_j$.
For every choice of the remaining homogeneous polynomials $F_{j,\mu}$ with bounded holomorphic coefficients on $V_j$ ($j\in J$, $\mu>\nu$) for which~\eqref{eq:inverse-norm-series} has positive radius of convergence, the local solutions $u_j$ of~\eqref{eq:inverse-equation} vanishing on $U_j$ satisfy
\[
 T_{jk}u_k-u_j\in(\mathcal I_Z^{\nu+1})^{\oplus r}
 \qquad(j,k\in J)
\]
as germs along $Z$.\hfill$\Box$\par

\medskip
For ({\bf Assertion})$_1$ there are no coefficients to choose.
For every convergent completion, Lemma~\ref{lem:inverse-solutions} gives solutions $u_j$ vanishing on $U_j$ with $u_j-s_j\in(\mathcal I_Z^2)^{\oplus r}$, so Condition I gives the required comparison of type $1$.
Suppose that ({\bf Assertion})$_\nu$ has been established with the coefficients through degree $\nu$ fixed.
For the purpose of identifying the next Ueda class, use~\eqref{eq:inverse-equation} with $F_{j,\mu}=0$ for all $j\in J$ and $\mu>\nu$.
The power series~\eqref{eq:inverse-norm-series} is then a polynomial, and ({\bf Assertion})$_\nu$ gives solutions $u_j$ vanishing on $U_j$ and forming a system of type $\nu$.
By the coefficient description of the Ueda class in \S\ref{subsec:formal}, its degree-$(\nu+1)$ discrepancy defines the cocycle
\[
 g_{\nu+1}:=\{(U_{jk},g_{jk,\nu+1})\}_{j,k\in J}
 \in\check Z^1\!\left(\mathcal U,
       \OO_Z(N_{Z/X}\otimes S^{\nu+1}N_{Z/X}^*)\right).
\]
Its class is the $\nu$-th Ueda class of this system.
Since $(Z,X)$ is of infinite type, Proposition~\ref{prop:well-defined} implies $[g_{\nu+1}]=0$; hence $g_{\nu+1}$ is a coboundary on the fixed Leray cover.

For $j\in J_{\reg}$ and $k\in J$, compute its polynomial representative as follows.
Put
\[
 B_{j,<\nu+1}(z_j;\xi):=\xi+\sum_{\mu=2}^{\nu}F_{j,\mu}(z_j;\xi).
\]
As in \S\ref{subsec:induction-overview}, we expand the same $T_{jk}s_k$ in two ways on a neighborhood of $U_{jk}$.
The transition and the inverse equation on $V_j$ give
\[
 T_{jk}s_k=u_j+\sum_{\mu=2}^{\nu}F_{j,\mu}(z_j;u_j)+f_{jk}(z_j,w_j).
\]
On the other hand, the inverse equation on $V_k$ gives
\[
 T_{jk}s_k=T_{jk}u_k+\sum_{\mu=2}^{\nu}T_{jk}F_{k,\mu}(z_j,w_j;u_k).
\]
Subtracting these two expressions gives
\[
 T_{jk}u_k-u_j
 =f_{jk}(z_j,w_j)+\sum_{\mu=2}^{\nu}
 \bigl(F_{j,\mu}(z_j;u_j)-T_{jk}F_{k,\mu}(z_j,w_j;u_k)\bigr).
\]
By the type-$\nu$ comparison, replacing $u_k$ by $T_{kj}u_j$ in a term of degree $\mu\geq2$ changes that term by an element of $(\mathcal I_Z^{\nu+\mu})^{\oplus r}\subset(\mathcal I_Z^{\nu+2})^{\oplus r}$.
Substitute $u_j=\xi$ and $w_j=B_{j,<\nu+1}(z_j;\xi)$, and take the degree-$(\nu+1)$ part in $\xi$.
The source terms and the target terms with coefficients frozen at $w_j=0$ have degree at most $\nu$.
Denote by $H^{\mathrm{trans}}_{jk,\nu+1}(z_j;\xi)$ the homogeneous part of degree $\nu+1$ in $\xi$ of
\[
 f_{jk}(z_j,B_{j,<\nu+1}(z_j;\xi)),
\]
and by $H^{\mathrm{base}}_{jk,\nu+1}(z_j;\xi)$ the homogeneous part of degree $\nu+1$ in $\xi$ of
\[
 \sum_{\mu=2}^{\nu}T_{jk}\Bigl(
 F_{k,\mu}(z_j,B_{j,<\nu+1}(z_j;\xi);T_{kj}\xi)
 -F_{k,\mu}(z_j,0;T_{kj}\xi)\Bigr).
\]
These homogeneous parts are taken after the substitution for $w_j$; only finitely many Taylor coefficients are used.
Both have holomorphic coefficients on $U_j\cap U_k$.
The second measures the transverse variation of the chosen extended coefficients.
For $k\in J_{\reg}$ it is the base-coordinate contribution illustrated in \S\ref{subsec:induction-overview}; for $k\in J_{\sing}$ it uses the actual extension on $V_k$ instead.
Consequently,
\begin{equation}\label{eq:discrepancy}
 g_{jk,\nu+1}=H^{\mathrm{trans}}_{jk,\nu+1}-H^{\mathrm{base}}_{jk,\nu+1}.
\end{equation}
The two contributions need not separately be cocycles; the coboundary equation is solved for their difference.
This coefficient comparison follows Ueda's argument \cite[\S4.2]{Ueda} in its higher-codimensional form \cite[\S4.3--4.6]{Koi20}, \cite[\S3.1--3.3]{GS}, with the extended coefficients from each $V_k$ expressed in the $j$-coordinates.

Fix $j\in J_{\reg}$ and $k\in J$. We estimate the two terms in~\eqref{eq:discrepancy} on $U_j\cap U_k^*$. Both are obtained by taking the part of degree $\nu+1$ in $\xi$ after substituting $w_j=B_{j,<\nu+1}(z_j;\xi)$. The inductive bounds on the terms in this substitution give its one-variable majorant:
\[
 B_{j,<\nu+1}(z_j;\xi)=\xi+\sum_{\lambda=2}^{\nu}F_{j,\lambda}(z_j;\xi),
 \qquad
 A_{<\nu+1}(t):=t+\sum_{\lambda=2}^{\nu}A_\lambda t^\lambda.
\]

First consider $H^{\mathrm{trans}}_{jk,\nu+1}$. By the first-order comparison, the expansion of $f_{jk}$ in $w_j$ starts in degree two. Write
\[
 f_{jk}(z_j,w_j)=\sum_{d\ge2} f_{jk,d}(z_j;w_j),
\]
where $f_{jk,d}(z_j;\cdot)$ is homogeneous of degree $d$. Cauchy's formula on the transverse polydiscs of radius $\eta$ bounds each Taylor coefficient of degree $d$ by $M\eta^{-d}$. There are at most $r^d$ such coefficients and the Fischer weights are at most $1$. Since $R\ge\sqrt r/\eta$, it follows that
\begin{equation}\label{eq:cauchy-transition}
 \norm{f_{jk,d}}_{L^\infty(U_j\cap U_k^*),\mathrm F,d}
 \le MR^d \qquad(d\ge2).
\end{equation}
For fixed $z_j$, apply Lemma~\ref{lem:fischer-composition} with $P(w)=f_{jk,d}(z_j;w)$ and $H(\xi)=B_{j,<\nu+1}(z_j;\xi)-\xi$. By~\eqref{eq:cauchy-transition}, the resulting majorant for this summand is $M\bigl(RA_{<\nu+1}(t)\bigr)^d$. The coefficient of $t^{\nu+1}$ in $A_{<\nu+1}(t)^d$ sums the products of the input bounds over the choices $q_1,q_2,\ldots,q_d$ with $q_1+q_2+\cdots+q_d=\nu+1$; each linear input contributes weight $1$. Summing over $d$ gives
\[
 \begin{aligned}
  \norm{H^{\mathrm{trans}}_{jk,\nu+1}}_{L^\infty(U_j\cap U_k^*),\mathrm F,\nu+1}
  &\le \text{coeff. of }t^{\nu+1}\text{ in }\sum_{d\ge2}M\bigl(RA_{<\nu+1}(t)\bigr)^d\\
  &= \text{coeff. of }t^{\nu+1}\text{ in }\frac{MR^2 A_{<\nu+1}(t)^2}{1-RA_{<\nu+1}(t)}.
 \end{aligned}
\]

Next consider $H^{\mathrm{base}}_{jk,\nu+1}$. For $2\le\mu\le\nu$, write
\[
 T_{jk}\bigl(F_{k,\mu}(z_j,w_j;T_{kj}\xi)-F_{k,\mu}(z_j,0;T_{kj}\xi)\bigr)
 =\sum_{d\ge1}G_{jk,\mu,d}(z_j;w_j,\xi),
\]
where $G_{jk,\mu,d}$ is homogeneous of degree $d$ in $w_j$ and of degree $\mu$ in $\xi$. Subtracting the value at $w_j=0$ removes the $d=0$ term. Condition IV places each transverse polydisc inside the same $V_k$ on which $F_{k,\mu}$ was bounded. Apply Cauchy's formula with values in the space of degree-$\mu$ coefficient tensors. Since the changes of frame preserve the Fischer norms, the same $R$ works for every $\mu$, and we obtain
\begin{equation}\label{eq:cauchy-correction}
 \norm{G_{jk,\mu,d}}_{L^\infty(U_j\cap U_k^*),\mathrm F,(d,\mu)}
 \le R^d\norm{F_{k,\mu}}_{L^\infty(V_k),\mathrm F,\mu}
 \qquad(d\ge1).
\end{equation}
Here $\mathrm F,(d,\mu)$ denotes the tensor-product Fischer norm in $w_j$ and $\xi$; the left-hand side is the supremum of this pointwise norm over $U_j\cap U_k^*$. Explicitly, for fixed $z_j,\mu,d$, put $G(w,\zeta):=G_{jk,\mu,d}(z_j;w,\zeta)$. In terms of its degree-$d$ coefficient polynomials $P_\beta$, this pointwise norm is given by
\[
 G(w,\zeta)=\sum_{|\beta|=\mu}P_\beta(w)\zeta^\beta,\qquad
 |G|_{\mathrm F,(d,\mu)}^2=\sum_{|\beta|=\mu}\frac{\beta!}{\mu!}|P_\beta|_{\mathrm F,d}^2.
\]
Apply Lemma~\ref{lem:fischer-composition} with $P=P_\beta$ and the same $H(\xi)=B_{j,<\nu+1}(z_j;\xi)-\xi$. Only $w$ is replaced by $B_{j,<\nu+1}$:
\[
 G\bigl(B_{j,<\nu+1}(z_j;\xi),\xi\bigr)
   =\sum_{|\beta|=\mu} P_\beta\bigl(\xi+H(\xi)\bigr)\,\xi^\beta.
\]
Combine the bounds for the $P_\beta$ in the stated norm; setting $\zeta=\xi$ symmetrizes the remaining inputs without increasing the norm. The factor $\xi^\beta$ already has degree $\mu$, so the degrees of the substituted inputs satisfy $q_1+q_2+\cdots+q_d=\nu+1-\mu$.

Thus~\eqref{eq:cauchy-correction} and the inductive bound give, on summing over $\mu$ and $d$,
\[
 \begin{aligned}
  \norm{H^{\mathrm{base}}_{jk,\nu+1}}_{L^\infty(U_j\cap U_k^*),\mathrm F,\nu+1}
  &\le \text{coeff. of }t^{\nu+1}\text{ in }\sum_{\mu=2}^{\nu}\sum_{d\ge1}
    A_\mu t^\mu\bigl(RA_{<\nu+1}(t)\bigr)^d\\
  &= \text{coeff. of }t^{\nu+1}\text{ in }\left(\sum_{\mu=2}^{\nu} A_\mu t^\mu\right)
    \frac{RA_{<\nu+1}(t)}{1-RA_{<\nu+1}(t)}.
 \end{aligned}
\]

For cochains with values in $N_{Z/X}\otimes S^{\nu+1}N_{Z/X}^*$, let $\norm{\cdot}_{*,\mathrm F,\nu+1}$ be the seminorm of \S\ref{subsec:KS} for the induced metric $h_{\nu+1}$. Both $A_{<\nu+1}(t)$ and $\sum_{\mu=2}^{\nu}A_\mu t^\mu$ are bounded coefficientwise by $A(t)$. Hence~\eqref{eq:discrepancy} and the two estimates give
\[
 \norm{g_{\nu+1}}_{*,\mathrm F,\nu+1}
 \le\text{coeff. of }t^{\nu+1}\text{ in }
 \frac{(MR^2+R)A(t)^2}{1-RA(t)}
 =e_\nu A_{\nu+1}.
\]
Here the last equality is the defining relation for $A(t)$ in degree $\nu+1$; the coefficient is determined before $F_{j,\nu+1}$ is chosen.

Apply Lemma~\ref{lem:ueda-trick} to the entire cocycle $g_{\nu+1}$ and Lemma~\ref{lem:KS} to choose
\[
 a_{\nu+1}:=\{(U_j,a_{j,\nu+1})\}_{j\in J}
 \in\check C^0\!\left(\mathcal U,
       \OO_Z(N_{Z/X}\otimes S^{\nu+1}N_{Z/X}^*)\right)
\]
satisfying
\[
 \check\delta a_{\nu+1}=g_{\nu+1},\qquad
 \norm{a_{\nu+1}}_{\mathcal U,h_{\nu+1}}
 \leq2K_{\nu+1}\norm{g_{\nu+1}}_{*,\mathrm F,\nu+1}.
\]
(Recall that $g_{\nu+1}$ represents the $\nu$-th Ueda class of this system, which vanishes by the infinite-type assumption and Proposition~\ref{prop:well-defined}.)
Here a correction assigns to each generator of $\mathcal I_Z/\mathcal I_Z^2$ its degree-$(\nu+1)$ term.
Thus~\eqref{eq:graded-ideal} identifies the coefficient sheaf with
\[
 \shHom_{\OO_Z}(\mathcal I_Z/\mathcal I_Z^2,\mathcal I_Z^{\nu+1}/\mathcal I_Z^{\nu+2})
 \cong\OO_Z(N_{Z/X}\otimes S^{\nu+1}N_{Z/X}^*).
\]
In the fixed flat frames, regard each $a_{j,\nu+1}$ as a homogeneous vector polynomial.
Extend the coefficients of this same $a_{j,\nu+1}$ to $V_j$ with the constant $D_{\nu+1}$ fixed above, and call the resulting homogeneous polynomial $F_{j,\nu+1}$.
For $j\in J_{\reg}$ use $\ExtOp_j$, so these coefficients depend only on $z_j$.
For $k\in J_{\sing}$ choose extensions with the bound $D_{\nu+1}$; no linear choice of extensions is required here.
We obtain
\[
 \max_{j\in J}\norm{F_{j,\nu+1}}_{L^\infty(V_j),\mathrm F,\nu+1}
 \leq D_{\nu+1}\norm{a_{\nu+1}}_{\mathcal U,h_{\nu+1}},
\]
and the right-hand side satisfies
\[
 D_{\nu+1}\norm{a_{\nu+1}}_{\mathcal U,h_{\nu+1}}
 \leq2K_{\nu+1}D_{\nu+1}\norm{g_{\nu+1}}_{*,\mathrm F,\nu+1}.
\]
By the estimate for $g_{\nu+1}$ and the hypothesis of the theorem, this last expression is at most
\[
 2K_{\nu+1}D_{\nu+1}e_\nu A_{\nu+1}\leq A_{\nu+1}.
\]

Keep this choice and now complete the coefficients in degrees $\mu>\nu+1$ arbitrarily, subject to convergence of~\eqref{eq:inverse-norm-series}.
For this completion, again let $u_j$ denote the solution vanishing on $U_j$.
By ({\bf Assertion})$_\nu$ they form a system of type $\nu$.
In the comparison of their inverse equations, terms of degree $\mu>\nu+1$ lie in $(\mathcal I_Z^{\nu+2})^{\oplus r}$.
The transverse variation of a coefficient of $F_{k,\nu+1}$ also contributes only in degrees at least $\nu+2$.
For the lower-degree terms, replacing $u_k$ by $T_{kj}u_j$ has the error already estimated above.
The new term of degree $\nu+1$ in $w_j$ cannot affect $H^{\mathrm{trans}}_{jk,\nu+1}$, because $f_{jk}$ starts in degree two, or $H^{\mathrm{base}}_{jk,\nu+1}$, whose terms have positive $w_j$-degree and $\xi$-degree at least two.
Thus, for $j\in J_{\reg}$ and $k\in J$, the new correction subtracts 
$-a_{j,\nu+1}(\xi)+T_{jk}a_{k,\nu+1}(T_{kj}\xi)$ 
from $H^{\mathrm{trans}}_{jk,\nu+1}-H^{\mathrm{base}}_{jk,\nu+1}$, where the sections $a_{j,\nu+1}$ are written as homogeneous polynomials in their flat frames.
The degree-$(\nu+1)$ representative of the new discrepancy therefore vanishes. 
Reversing the ordered pair gives the same vanishing for $j\in J_{\sing}$, $k\in J_{\reg}$; distinct indices in $J_{\sing}$ have no overlap by Condition V.
Hence $T_{jk}u_k-u_j\in(\mathcal I_Z^{\nu+2})^{\oplus r}$ for every $j,k\in J$.
This proves ({\bf Assertion})$_{\nu+1}$ without changing any lower-degree coefficient.

The resulting infinite coefficient sequence satisfies the norm bounds in every degree, so~\eqref{eq:inverse-norm-series} is majorized by $A(t)$ and converges.
Lemma~\ref{lem:inverse-solutions} supplies the solutions $u_j$ vanishing on $U_j$.
Apply ({\bf Assertion})$_\nu$ for every $\nu$ to this same completed sequence and these solutions.
Their discrepancies belong to every power of $\mathcal I_Z$.
Krull's intersection theorem in the Noetherian local rings $\OO_{X,p}$, $p\in U_{jk}$, makes $T_{jk}u_k-u_j$ zero as a germ along $Z$.
A finite smaller cover and a restriction of the neighborhood then give the required equality on every overlap.
\end{proof}

\subsection{Consequences of Theorem~\ref{thm:criterion}}\label{subsec:criterion-consequences}
Let $X,Z$ and the fixed data of Conditions I--V be as in Theorem~\ref{thm:criterion}.
In both corollaries below, the extensions in Condition III are given by bounded linear sections $\ExtOp_j\colon H^\infty(U_j)\to H^\infty(V_j)$ of the restriction maps, with $\norm{\ExtOp_j}_{\mathrm{op}}\leq D$ for every $j\in J$. For $j\in J_{\reg}$ use the extension fixed in Condition II.
To avoid a factor depending on the number of coefficients, we test the coefficient polynomial against linear functionals rather than estimating its coefficients separately. Here $a\colon U_j\to W_\nu$ is the coefficient polynomial, viewed as the map $p\mapsto a(p;\cdot)$, with $W_\nu$ as in Lemma~\ref{lem:fischer-duality}. Extend its coefficients by $\ExtOp_j$. For every linear functional $\ell\colon W_\nu\to\C$ of norm at most $1$, linearity gives
\[
 \ell\circ(\ExtOp_j a)=\ExtOp_j(\ell\circ a).
\]
Applying the bound for $\ExtOp_j$ to $\ell\circ a$ and taking the supremum over $\ell$, we may take $D_\nu=D$ by Lemma~\ref{lem:fischer-duality}.
It remains to estimate $K_\nu$: uniformly in $\nu$ in the finite-order case, and in terms of the distance from $L^{\nu-1}$ to the trivial line bundle in the Diophantine case.

\begin{corollary}\label{cor:finite-monodromy}
Let $X$ be a non-singular complex manifold of pure dimension $n\geq2$, and let $Z\subset X$ be a connected compact reduced local complete intersection of pure codimension $r\in\{1, 2, \dots, n\}$ with at most isolated singularities.
Assume that $(Z,X)$ admits a cover and a local defining system $\{(V_j,s_j)\}_{j\in J}$ satisfying Conditions I--V of \S\ref{subsec:analytic-setting}. Fix such data.
Assume that $(Z,X)$ is of infinite type and that the extensions in Condition III can be chosen as bounded linear operators with norms at most a common constant $D$.
If $N_{Z/X}$ is of finite order, there exists 
a local defining system $\{(V_j', u_j)\}_{j\in J}$ compatible with the prescribed first-order frames such that $u_j=T_{jk}u_k$ holds on each $V_j'\cap V_k'$, where the matrices $T_{jk}$ are the transitions of the prescribed unitary flat conormal frames.
\end{corollary}
\begin{proof}
Let $\pi\colon\widehat Z\to Z$ be the connected finite normal unramified cover corresponding to the kernel of the monodromy representation of $N_{Z/X}$. Give $\widehat Z$ the pulled-back complex structure and put $\widehat{\mathcal U}:=\{\pi^{-1}(U_j)\}_{j\in J}$.
Let $\widehat K$ be the constant in Lemma~\ref{lem:KS} for the trivial line bundle on $\widehat Z$ with its standard metric and the cover $\widehat{\mathcal U}$.

Fix $\nu\geq2$ and put $E_\nu:=N_{Z/X}\otimes S^\nu N_{Z/X}^*$, with its induced flat metric $h_\nu$. Choose a global orthonormal flat frame of $\pi^*N_{Z/X}$. The induced trivialization identifies each fiber of $\pi^*E_\nu$ isometrically with $W_\nu$. For a bounded coboundary $g$ on $\mathcal U$ with values in $E_\nu$, write $\widehat g=\pi^*g$ in this trivialization and choose a primitive $b=\{(\pi^{-1}(U_j),b_j)\}_{j\in J}$ of $\widehat g$. Thus $b$ and $\widehat g$ are $W_\nu$-valued cochains.
Fix $j_0\in J$ and $\widehat p_0\in\pi^{-1}(U_{j_0})$. Subtract the constant vector $b_{j_0}(\widehat p_0)$ from every component $b_j$, so that $b_{j_0}(\widehat p_0)=0$ and $\check\delta b=\widehat g$ still holds.

For every linear functional $\ell\colon W_\nu\to\C$ of norm at most $1$, we have $\ell\circ b\in\check C^0(\widehat{\mathcal U},\OO_{\widehat Z})$ and
\[
 \check\delta(\ell\circ b)=\ell\circ\widehat g\in\check B^1(\widehat{\mathcal U},\OO_{\widehat Z}).
\]
By Lemma~\ref{lem:KS}, we can choose $a=\{(\pi^{-1}(U_j),a_j)\}_{j\in J}\in\check C^0(\widehat{\mathcal U},\OO_{\widehat Z})$ satisfying
\[
 \check\delta a=\ell\circ\widehat g,\qquad
 \norm a_{\widehat{\mathcal U}}\leq\widehat K\norm{\ell\circ\widehat g}_{\widehat{\mathcal U}}.
\]
The differences $a_j-\ell\circ b_j$ agree on overlaps and hence define a global holomorphic function on $\widehat Z$. This function is constant because $\widehat Z$ is connected, compact and reduced. Evaluating it at $\widehat p_0$ gives
\[
 \ell\circ b_j=a_j-a_{j_0}(\widehat p_0)\quad(j\in J),\qquad
 \norm{\ell\circ b}_{\widehat{\mathcal U}}\leq2\norm a_{\widehat{\mathcal U}}\leq2\widehat K\norm{\widehat g}_{\widehat{\mathcal U}}.
\]
Taking the supremum over $\ell$ as in Lemma~\ref{lem:fischer-duality} yields $\norm b_{\widehat{\mathcal U}}\leq2\widehat K\norm{\widehat g}_{\widehat{\mathcal U}}$, with the same $\widehat K$ in every degree.

Average $b$ over the deck group. Since $\widehat g=\pi^*g$ is invariant, the average is still a primitive of $\widehat g$. The deck transformations preserve each $\pi^{-1}(U_j)$ and act unitarily on the fibers, so averaging does not increase the norm.
The average descends to a primitive of $g$ on $\mathcal U$ with norm at most $2\widehat K\norm g_{\mathcal U,h_\nu}$. Thus we may take $K_\nu\leq2\widehat K$ for every $\nu\geq2$. Since $D_\nu=D$, the constant sequence $e_\mu=(4\widehat K D)^{-1}$ satisfies the hypotheses of Theorem~\ref{thm:criterion}.
\end{proof}

\begin{corollary}\label{cor:diophantine}\label{thm:scalar-criterion}\label{subsec:scalar-rank}
Let $X$ be a non-singular complex manifold of pure dimension $n\geq2$, and let $Z\subset X$ be a connected compact reduced local complete intersection of pure codimension $r\in\{ 1, 2, \dots, n\}$ with at most isolated singularities.
Assume that $(Z,X)$ admits a cover and a local defining system $\{(V_j,s_j)\}_{j\in J}$ satisfying Conditions I--V of \S\ref{subsec:analytic-setting}. Fix such data.
Assume that $(Z,X)$ is of infinite type and that the extensions in Condition III can be chosen as bounded linear operators with norms at most a common constant $D$.
Let $N_{Z/X}\cong L^{\oplus r}$ and $L\in\mathcal T\subset\mathcal P(Z)$, where $\mathcal T$ is a closed subgroup equipped with a Euclidean distance as in \S\ref{subsec:torus}.
If $L$ is Diophantine in $\mathcal T$ and the uniform estimate~\eqref{eq:uniform-ueda-transfer} holds on the induced cover $\{Z\cap V_j\}_{j\in J}$, the local defining system $\{(V_j', u_j)\}_{j\in J}$ can be chosen so that $u_j=t_{jk}u_k$ holds on each $V_j'\cap V_k'$ for the ${\rm U}(1)$-valued locally constant transition $t_{jk}$ of $L^{-1}$.
\end{corollary}
\begin{proof}
For $\nu\geq2$ the coefficient bundle is a direct sum of copies of one line bundle:
\[
 N_{Z/X}\otimes S^\nu N_{Z/X}^*
 \cong (L^{1-\nu})^{\oplus r\binom{\nu+r-1}{r-1}}\cong L^{1-\nu}\otimes W_\nu.
\]
Since $L$ is Diophantine in $\mathcal T$, $L^{1-\nu}$ is nontrivial. By Lemma~\ref{lem:parallel} it has no nonzero global holomorphic section, so a coboundary with values in $L^{1-\nu}$ has a unique primitive.
Let $b$ be a primitive of a bounded coboundary $g$ with values in the displayed direct sum. For every linear functional $\ell\colon W_\nu\to\C$ of norm at most $1$, apply the bundle map
\[
 \mathrm{id}_{L^{1-\nu}}\otimes\ell\colon L^{1-\nu}\otimes W_\nu\longrightarrow L^{1-\nu}
\]
to $b$ and $g$. The resulting $L^{1-\nu}$-valued primitive is unique, so estimate~\eqref{eq:uniform-ueda-transfer} applies to it. Taking the supremum over $\ell$ by Lemma~\ref{lem:fischer-duality} in unitary flat local frames of $L^{1-\nu}$, and using invariance of $d_{\mathcal T}$ under inversion, we may take
\[
 K_\nu=\frac{K_{\mathcal T}}{d_{\mathcal T}(\mathbb I_Z,L^{\nu-1})},
\]
independently of the number of summands. With $D_\nu=D$, put
\[
 e_\mu=\frac{d_{\mathcal T}(\mathbb I_Z,L^\mu)}{2D K_{\mathcal T}}\qquad(\mu\geq1).
\]
Example~\ref{ex:diophantine-sequence} gives the two inequalities in Theorem~\ref{thm:siegel}, and $2K_\nu D_\nu=1/e_{\nu-1}$. Theorem~\ref{thm:criterion} now gives the conclusion.
\end{proof}
\section{Local \texorpdfstring{$L^\infty$}{L-infinity} extension from plane curves}\label{sec:extensions}
By Theorem~\ref{thm:criterion} and Corollaries~\ref{cor:finite-monodromy} and~\ref{cor:diophantine}, to obtain linearization in the infinite-type cases of the main theorems, it remains to construct an open cover and a local defining system satisfying Conditions I--V, with the extensions in Condition III given by bounded linear operators.
As local preparations for this construction, this section treats bounded holomorphic extension from reduced plane curves and transverse discs of fixed radius within the same extension domains.
In \cite[\S4]{Koi17}, which treats nodes, and \cite[Lemma 2.6]{KoiU24}, which treats an ordinary cusp, extensions are constructed using descriptions adapted to the respective singularities.
The arguments in this section generalize these constructions to reduced plane curves.

Throughout this section, $(x,y)$ denotes the standard complex coordinates on $\C^2$.
Let $\widehat V\subset\C^2$ be an open neighborhood of the origin and let $\widehat U\subset\widehat V$ be a reduced curve through the origin, possibly singular there.
After shrinking these neighborhoods, we construct bounded holomorphic extensions from the curve and prepare compatible transverse coordinates.
In applying these results to $(X,Z)=(S,C)$ in \S\ref{subsec:common-setting}, a singular point of $C$ is represented by the origin, and the sets $U\subset V$ constructed below become $U_k\subset V_k$ for $k\in J_{\sing}$.
The extensions provide Condition III, while the coordinates near the boundary are used for Conditions II, IV, and V.

\subsection{Bounded extension from curves defined by polynomials}\label{subsec:weierstrass}
We first consider the case in which $\widehat U$ is defined by a monic polynomial in $y$.
Suppose that, after shrinking $\widehat V$, a reduced defining function has the form
\[
 P(x,y)=y^\kappa+c_1(x)y^{\kappa-1}+c_2(x)y^{\kappa-2}+\cdots+c_\kappa(x),\qquad P(0,y)=y^\kappa,
\]
where $\kappa\in\Z_{\geq1}$ and $c_1,c_2,\ldots,c_\kappa$ are holomorphic functions of $x$ near $0$.
Choose positive real numbers $b_0,b$ with $b_0<b$ small enough that $\{0\}\times\overline{\Delta}_b\subset\widehat V$.
Then choose $a^+>0$ sufficiently small that $P$ is holomorphic on an open neighborhood of $\overline{\Delta}_{a^+}\times\overline{\Delta}_b\subset\widehat V$.
Since $P$ is reduced, its discriminant $\mathfrak d$ with respect to $y$ is not identically zero.
By decreasing $a^+$, we may arrange
\begin{equation}\label{eq:discriminant}
 \mathfrak d(x)\ne0\qquad(0<|x|\leq a^+).
\end{equation}
As $P(0,y)=y^\kappa$, a further decrease of $a^+$ ensures that all roots of $P(x,\cdot)$ lie in $|y|<b_0$ for $|x|\leq a^+$.
Choose a real number $a$ with $0<a<a^+$ and put $V:=\Delta_a\times\Delta_b$ and $U:=\widehat U\cap V=\{(x,y)\in V\mid P(x,y)=0\}$.
The unramified fibers of the projection $\pi\colon U\to\Delta_a$ defined by $\pi(x,y):=x$ consist of $\kappa$ points.

\begin{figure}[H]
\centering
\includegraphics{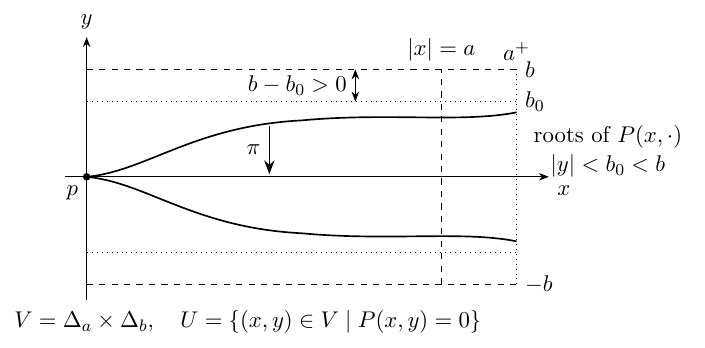}
\caption{Finite projection and the margin $b-b_0$.}
\label{fig:projection}
\end{figure}

\begin{lemma}\label{lem:remainder}
Let $P,a^+,a,b,U,V$ be the polynomial and domains specified at the beginning of this subsection.
For each $f\in\OO_U(U)$, there exist unique $f_0,f_1,\ldots,f_{\kappa-1}\in\OO_{\Delta_a}(\Delta_a)$ satisfying
\[
 (\ExtOp f)(x,y):=\sum_{\nu=0}^{\kappa-1}f_\nu(x)y^\nu,\qquad (\ExtOp f)|_U=f.
\]
The map $\ExtOp\colon\OO_U(U)\to\OO_V(V)$ is linear.
\end{lemma}
\begin{proof}
Since $V$ is a pseudoconvex domain in $\C^2$, the Oka--Cartan fundamental theorems imply that one can choose a holomorphic extension $\widetilde f\in\OO_V(V)$ of $f$.
Choose a real number $b_1$ with $b_0<b_1<b$ and take the remainder $\mathsf R_{P(x,\cdot)}(\widetilde f(x,\cdot))$ from Lemma~\ref{lem:cauchy-interpolation} in the $y$-variable.
The integration circle can be fixed as $|\zeta|=b_1$, so its coefficients depend holomorphically on $x$ and extend across $x=0$.
For every $(x,y)\in U$, Lemma~\ref{lem:cauchy-interpolation} gives
\[
 \mathsf R_{P(x,\cdot)}\bigl(\widetilde f(x,\cdot)\bigr)(y)=f(x,y).
\]
For $x\ne0$, the values at the $\kappa$ distinct roots uniquely determine a polynomial of degree at most $\kappa-1$.
The identity theorem for the coefficients gives uniqueness also at $x=0$, independently of the initial extension.
Linearity follows from uniqueness.
\end{proof}

\begin{proposition}\label{prop:polydisc-extension}
Let $P,a^+,a,b,U,V$ be as at the beginning of \S\ref{subsec:weierstrass}, and let $\ExtOp$ be as in Lemma~\ref{lem:remainder}.
There exists $D<\infty$, depending on the fixed $P,a,b$, such that
\[
 \ExtOp\colon H^\infty(U)\longrightarrow H^\infty(V),\qquad
 \norm{\ExtOp f}_{L^\infty(V)}\leq D\norm f_{L^\infty(U)}.
\]
\end{proposition}
\begin{proof}
Fix a real number $c$ with $0<c<a$.
For $c\leq|x|\leq a$, the distances between distinct roots are uniformly bounded below by $\delta>0$.
Applying~\eqref{eq:lagrange-bound} on each fiber gives
\[
 |(\ExtOp f)(x,y)|\leq
 \kappa\left(\frac{b+b_0}{\delta}\right)^{\kappa-1}\norm f_{L^\infty(U)}
       \qquad(c\leq|x|<a,\ |y|<b).
\]
For fixed $y\in\Delta_b$, the function $x\mapsto(\ExtOp f)(x,y)$ is holomorphic on all of $\Delta_a$.
The estimate on the circle $|x|=c$ and the maximum principle extend the same estimate to $|x|\leq c$.
\end{proof}

\subsection{Prescribed defining functions and uniform inverse coordinates}\label{subsec:local-extension-literature}\label{subsec:collar-lemma}
We now treat a prescribed holomorphic defining function $s$ of $\widehat U$ on $\widehat V$, without assuming that $s$ is a polynomial in $y$.
After changing the coordinates $(x,y)$ if necessary and shrinking $\widehat V$, the Weierstra\ss{} preparation theorem reduces the extension problem to \S\ref{subsec:weierstrass}: it gives
\begin{equation}\label{eq:weierstrass}
 s(x,y)=e(x,y)P(x,y),
\end{equation}
where $P$ is a reduced monic polynomial of the form considered there and $e$ is holomorphic with $e(p)\ne0$ for every $p\in\widehat V$
(\cite[Theorems III.1.28--III.1.29]{ANNS}; \cite[II, (2.1)]{Demailly}).
Choose $b_0,b,a^+,a$ as in \S\ref{subsec:weierstrass}, keeping $\overline{\Delta}_{a^+}\times\overline{\Delta}_b$ inside $\widehat V$.
In particular, both $P$ and $e$ are holomorphic on an open neighborhood of this closed polydisc, and $e$ is nonzero there.
Put
\[
 V:=\Delta_a\times\Delta_b,\qquad
 U:=\widehat U\cap V=\{(x,y)\in V\mid s(x,y)=0\}=\{(x,y)\in V\mid P(x,y)=0\}.
\]
Proposition~\ref{prop:polydisc-extension} supplies the extension required in Condition III.
We use $P$ for this extension, and the same prescribed function $s=eP$ for the transverse coordinates.

We next prepare product coordinates near the boundary of $U$ for Conditions II, IV, and V.
In the application described at the beginning of this section, Condition V requires $U_k^*=U_k$ for $k\in J_{\sing}$.
The transverse discs must therefore stay inside the same extension domain $V$ even when their points on $U$ approach its boundary.
Choose a real number $c$ with $0<c<a$ and put
\[
 A:=\{x\in\C\mid c\leq|x|\leq a^+\},\qquad
 K:=\{(x,y)\in A\times\overline{\Delta}_{b_0}\mid P(x,y)=0\}.
\]
The set $K$ is compact.
For the local inverse coordinates below, denote the base disc by $B$, the neighborhood over it by $\Omega$, and the transverse width by $\varepsilon_0$.

\begin{figure}[H]
\centering
\includegraphics{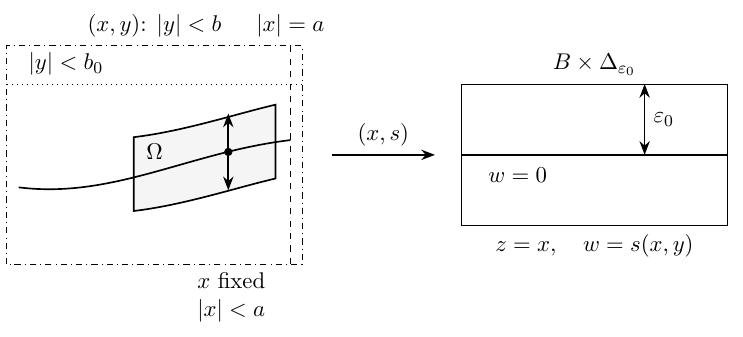}
\caption{Product coordinates in one local inverse branch.}
\label{fig:fixed-radius}
\end{figure}

\begin{lemma}\label{lem:uniform-inverse}
For $s=eP,A,K$ as in this subsection, there exists $\varepsilon_0>0$ such that the following choices can be made for every $q=(x_q,y_q)\in K$.
There exist an open disc $B\subset\C$ centered at $x_q$, an open neighborhood $\Omega\subset\C\times\Delta_b$ of $q$, and a holomorphic function
\[
 Y\in\Gamma(B\times\Delta_{\varepsilon_0},\OO_{B\times\Delta_{\varepsilon_0}})
\]
such that
\[
 \Omega\longrightarrow B\times\Delta_{\varepsilon_0},\qquad
 (x,y)\longmapsto(z,w)=(x,s(x,y))
\]
is biholomorphic, with inverse $(z,w)\mapsto(z,Y(z,w))$.
One has $|Y(z,w)|<b$, and for every $z\in B\cap\Delta_a$,
\[
 \{(z,Y(z,w))\mid w\in\Delta_{\varepsilon_0}\}\subset\Delta_a\times\Delta_b.
\]
\end{lemma}
\begin{proof}
By the discriminant condition~\eqref{eq:discriminant}, we have $\frac{\partial P}{\partial y}\ne0$ on $K$, and $\frac{\partial s}{\partial y}=e\frac{\partial P}{\partial y}\ne0$ there.
Thus the Jacobian of $(x,y)\mapsto(x,s(x,y))$ is nonzero at every point of $K$.
The holomorphic inverse function theorem applies also at points with $|x|=a^+$, since the functions are holomorphic on an open neighborhood of the fixed closed polydisc.

At each point, restrict the domain of the inverse map to a product $B_\lambda\times\Delta_{\varepsilon_\lambda}$, with image in $\C\times\Delta_b$.
At $w=0$, these inverse branches give a relatively open cover of $K$.
If necessary, take smaller discs inside the base discs so that their zero sections still cover $K$.
Compactness gives a finite subcover; fix $\varepsilon_0>0$ smaller than every corresponding $\varepsilon_\lambda$.
For any $q\in K$, choose one of the selected inverse branches containing $q$, and choose a disc $B$ centered at $x_q$ inside its base disc.
Restrict the inverse map to $B\times\Delta_{\varepsilon_0}$ and let $\Omega$ be its image.
The inequality $|Y|<b$ follows from the initial choice of images.
Since the first component remains $x=z$, the final inclusion also follows.
\end{proof}

\section{Application to reduced curves in surfaces}\label{sec:construction}
\subsection{Construction of a cover satisfying Conditions I--V}\label{subsec:curve-cover-construction}
In this subsection we prove the following proposition.
\begin{proposition}\label{prop:curve-cover}
Let $S$ be a non-singular complex surface and let $C\subset S$ be a connected compact reduced curve.
For a unitary flat structure on $N_{C/S}\in\mathcal P(C)$, one can construct data satisfying Conditions I--V of \S\ref{subsec:common-setting} with $(X,Z)=(S,C)$.
The extensions in Condition III can be chosen as bounded linear operators.
If the monodromy of the flat structure has finite order $m$, its transitions can be taken to have values in $\{t\in\C\mid t^m=1\}$.
\end{proposition}

We first fix the local defining functions and bounded extension domains near the singular points.
We then choose the cover on $C$, extend it to neighborhoods in $S$, and finally choose a common transverse radius with the extension domains fixed.

\subsubsection{Preparations near the singular points}\label{subsec:singular-data}
First choose a finite open cover $\{\widehat V_\lambda\}_{\lambda\in\Lambda}$ of a neighborhood of $C$ such that every unitary flat line bundle on $C$ admits a flat trivialization on each $C\cap\widehat V_\lambda$ (see, for example, \cite[Lemma I.7.20 and Theorem III.2.55]{ANNS}).
On each $C\cap\widehat V_\lambda$, fix a flat frame for the prescribed unitary flat structure on $N_{C/S}^{-1}$.
After refining and shrinking the cover, choose a local defining function $\widehat s_\lambda$ inducing each frame.
Indeed, the ratio of the frame to the class of any local generator is a holomorphic unit on $C$; locally it extends to a holomorphic unit on the ambient space.
The singular points are finite in number, so the auxiliary cover can be chosen such that each singular point belongs to exactly one $\widehat V_\lambda$, and each $\widehat V_\lambda$ contains at most one singular point.
To do this, choose disjoint neighborhoods of the singular points, cover their complement on $C$ by open sets avoiding the singular points, and take a finite subcover.
This auxiliary index set $\Lambda$ is distinct from the index set $J$ of the final cover.

Denote the singular points by $p_k$ for $k\in J_{\sing}$.
For each $k$, let $\lambda(k)\in\Lambda$ be the unique index with $p_k\in\widehat V_{\lambda(k)}$, and let $s_k$ be the restriction of $\widehat s_{\lambda(k)}$ to a sufficiently small neighborhood of $p_k$.
Apply \S\ref{subsec:collar-lemma} to this prescribed defining function.
Choose holomorphic linear coordinates $(x_k,y_k)$ on that neighborhood and prepare
\[
 s_k=e_kP_k,\qquad
 P_k(x_k,y_k)=y_k^{\kappa_k}+c_{k,1}(x_k)y_k^{\kappa_k-1}+c_{k,2}(x_k)y_k^{\kappa_k-2}+\cdots+c_{k,\kappa_k}(x_k).
\]
Here $e_k$ denotes the unit in this representation.
In what follows, identify each coordinate neighborhood with an open subset of $\C^2$ by means of $(x_k,y_k)$.
Choose the outer coordinate neighborhoods to be pairwise disjoint, and fix the following numbers in this order.
\begin{enumerate}[label=(\arabic*)]
\item Choose positive radii $b_{0,k},b_k,b_k^+$ with $b_{0,k}<b_k<b_k^+$ within the domain of $P_k,e_k$.
\item Choose $a_k^+>0$ sufficiently small so that all roots lie in $|y_k|<b_{0,k}$ for $|x_k|\leq a_k^+$, and the discriminant is nonzero for $0<|x_k|\leq a_k^+$.
Take these closed polydiscs inside the chosen coordinate neighborhoods.
\item Choose real numbers $a_{0,k},a_{1,k},a_k$ with $0<a_{0,k}<a_{1,k}<a_k<a_k^+$ and put
\[
 V_k=\{(x_k,y_k)\in\C^2\mid |x_k|<a_k,\ |y_k|<b_k\},\qquad U_k=C\cap V_k,
 \qquad U_k^*=U_k.
\]
\end{enumerate}
Each $U_k$ is connected, since every connected component maps onto $\Delta_{a_k}$ under the finite projection $x_k$ and the fiber over $0$ consists of $p_k$ alone.

Define the inner part near each singular point that will be removed later by
\[
 U_{k,\mathrm{in}}:=\{(x_k,y_k)\in U_k\mid |x_k|<a_{1,k}\}.
\]
Each $V_k$ admits the bounded extension operator of Proposition~\ref{prop:polydisc-extension}; denote its norm by $D_k$.
Apply Lemma~\ref{lem:uniform-inverse} on $a_{0,k}\leq|x_k|\leq a_k^+$ and fix a common transverse radius $\varepsilon_{0,k}>0$.
\begin{figure}[H]
\centering
\includegraphics{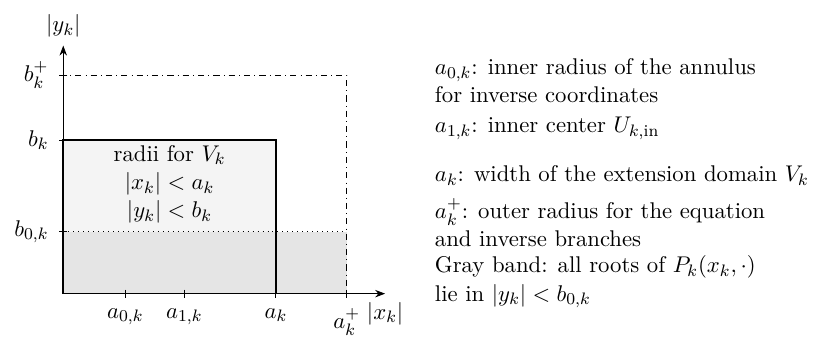}
\caption{Arrangement of radii in the $(|x_k|,|y_k|)$-plane.}
\label{fig:radii-map}
\end{figure}

\subsubsection{Construction of a cover on the curve}\label{subsec:ordinary-centers}
\begin{figure}[H]
\centering
\includegraphics{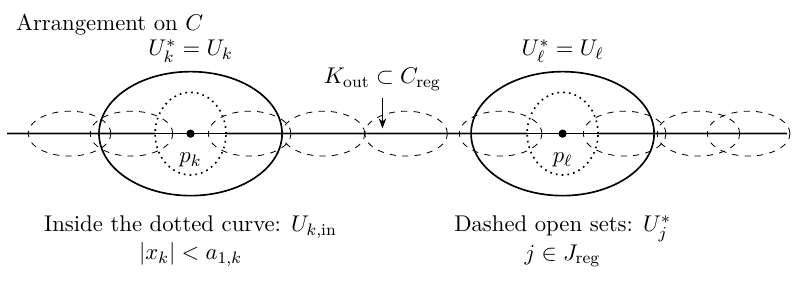}
\caption{Arrangement of $K_{\mathrm{out}}$ and the smaller cover.}
\label{fig:outside-cover}
\end{figure}

Fix the curve $C\subset S$, the data $s_k,V_k,U_k$ near the singular points, and the radii 
$a_{0,k}, a_{1,k}, a_k, a_k^+, b_{0,k}, b_k$, and $b_k^+$ from \S\ref{subsec:singular-data}.
In this subsection we choose open sets on $C$.
Removing the sets $U_{k,\mathrm{in}}$ defined in the preceding subsection gives
\[
 K_{\mathrm{out}}=C\setminus\bigcup_{k\in J_{\sing}}U_{k,\mathrm{in}},
\]
which is a compact subset of $C_{\Reg}$.
Choose a neighborhood of each of its points from the following two kinds of open sets.
Figure~\ref{fig:outside-cover} distinguishes the inner parts containing the singular points from the part to be covered by open sets $U_j$ on the regular locus.

\medskip\noindent\textbf{Open sets on the annular region near the boundary.}
For the part meeting $\overline U_k$, take one local inverse branch of the finite projection over $a_{0,k}<|x_k|<a_k^+$, and choose small base discs
\[
 B_j^{\mathrm{in}}\Subset B_j^{(0)}\Subset\widetilde B_j
 \Subset\{x_k\in\C\mid a_{0,k}<|x_k|<a_k^+\}.
\]
The inner and intermediate discs are provisional at this stage.
Choose $\widetilde B_j$ inside the base disc of one inverse branch given by Lemma~\ref{lem:uniform-inverse}.
Use the graph of this inverse branch and the coordinates
\[
 z_j=x_k,\qquad w_j=s_k.
\]
On this open set, take the restriction of the flat frame indexed by $k$.
Thus $t_{jk}=1$ and $s_j=s_k$ on the overlap between these regular and singular neighborhoods.
Since the outer neighborhoods of the singular points are pairwise disjoint, for this $j$ we have $\widetilde U_j\cap\overline U_\ell=\emptyset$ whenever $\ell\in J_{\sing}$ and $\ell\ne k$.
Here $\widetilde U_j$ is the graph over $\widetilde B_j$.

\medskip\noindent\textbf{The part away from the open sets containing singular points.}
On $C\setminus\bigcup_k\overline U_k$, choose small open sets in the regular locus $C_{\Reg}$ whose closures are also contained in this set.
Choose each such set inside some $C\cap\widehat V_\lambda$ of the auxiliary cover from \S\ref{subsec:singular-data}, and restrict its fixed flat frame.
Choose a defining function $s_j$ inducing that frame and coordinates $(z_j,w_j)$ with $w_j=s_j$.
More explicitly, identify a coordinate neighborhood $W\subset S$ with an open subset of $\C^2$.
In coordinates satisfying $C\cap W=\{(z,v)\in W\mid v=0\}$, write the ratio of the prescribed frame to $v\bmod\mathcal I_C^2$ as a holomorphic unit $h(z)$ in the base variable, and put $w_j=h(z)v$.
Here too, take $B_j^{\mathrm{in}}\Subset B_j^{(0)}\Subset\widetilde B_j$.

These two kinds of open sets cover $K_{\mathrm{out}}$.
Indeed, on $K_{\mathrm{out}}\cap\overline U_k$ we have $|x_k|\geq a_{1,k}>a_{0,k}$, so sets of the first kind cover this part; the other points are covered by sets of the second kind.
Around each point, choose the inner, intermediate, and outer sets together, and use compactness to take finitely many of them.
Denote the resulting finite index set by $J_{\reg}$, and put $J:=J_{\reg}\sqcup J_{\sing}$.
Write $U_j^{\mathrm{in}}$ and $U_j^{(0)}$ for the graphs corresponding to $B_j^{\mathrm{in}}$ and $B_j^{(0)}$.
Then $\{U_j^{\mathrm{in}}\}_{j\in J_{\reg}}$ covers $K_{\mathrm{out}}$.
For the singular-point neighborhoods, put $U_k^{(0)}:=U_k$ ($k\in J_{\sing}$).

For each pair of distinct indices $j,k\in J$ with $U_j^{(0)}\cap U_k^{(0)}\ne\emptyset$, choose a point $p_{jk}=p_{kj}\in U_j^{(0)}\cap U_k^{(0)}$.
For each $j\in J_{\reg}$, choose radii of concentric discs so that the resulting sets contain $\overline{U_j^{\mathrm{in}}}$ and all points $p_{jk}$ involving $j$, and satisfy
\[
 U_j^*\Subset U_j\Subset U_j^{(0)}\Subset\widetilde U_j.
\]
Denote the corresponding base discs by $B_j^*\Subset B_j$.
Keep the data near the singular points unchanged, with $U_k^*=U_k=U_k^{(0)}$.
Since the inner cover and one point of every nonempty intersection have been retained, the starred sets cover $C$ and, for every $j,k\in J$,
\[
 U_j^*\cap U_k^*\ne\emptyset
 \quad\Longleftrightarrow\quad U_j\cap U_k\ne\emptyset
 \quad\Longleftrightarrow\quad U_j^{(0)}\cap U_k^{(0)}\ne\emptyset.
\]
This fixes the open sets $U_j$ and $U_j^*$ once and for all.
Restrict the outer coordinates, inverse branches, and flat frames without changing them.

For empty intersections, the closures are also disjoint.
For $j,k\in J_{\reg}$, this follows because the closures lie in disjoint provisional open sets $U_j^{(0)}$ and $U_k^{(0)}$.
For $j\in J_{\reg}$ and $k\in J_{\sing}$, if the open set $U_j^{(0)}$ does not meet $U_k$, then it does not meet $\overline U_k$ either.
Thus $\overline U_j\cap\overline U_k=\emptyset$.
Moreover, $\overline V_k\cap C=\overline U_k$ gives $\overline U_j\cap\overline V_k=\emptyset$.

\begin{figure}[H]
\centering
\includegraphics{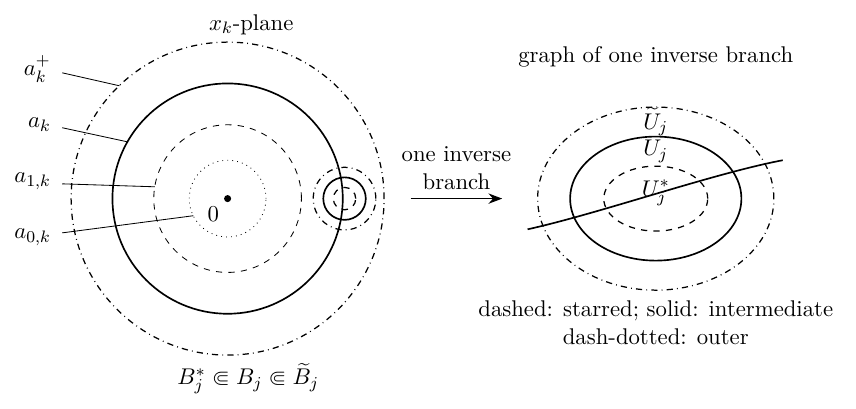}
\caption{Choice of open sets on one local inverse branch.}
\label{fig:cover}
\end{figure}

\subsubsection{Extension to neighborhoods of the curve}\label{subsec:ambient-patches}
Fix the data near the singular points from \S\ref{subsec:singular-data} and, for every $j\in J_{\reg}$, the open sets $U_j^*\Subset U_j\Subset\widetilde U_j$ on $C$ from \S\ref{subsec:ordinary-centers}.
For $j\in J_{\reg}$ chosen on the annular region near the boundary of $U_k$ with $k\in J_{\sing}$, use the inverse coordinates of Lemma~\ref{lem:uniform-inverse},
\[
 \Psi_j(z_j,w_j)=(z_j,Y_j(z_j,w_j)).
\]
Take $\varepsilon_j<\varepsilon_{0,k}$ and put $V_j=\Psi_j(B_j\times\Delta_{\varepsilon_j})$.
Choose $\varepsilon_j$ so that $\Psi_j$ is defined on a neighborhood of $\overline B_j\times\overline{\Delta}_{\varepsilon_j}$.
Then $V_j$ is a relatively compact Stein open set.
For $\ell\in J_{\sing}$ with $\ell\ne k$, the separation of the outer neighborhoods gives $V_j\cap V_\ell=\emptyset$.

For open sets of the second kind, also use the outer coordinates to put $V_j=\Psi_j(B_j\times\Delta_{\varepsilon_j})$.
Choose the transverse widths $\varepsilon_j$ on the regular locus simultaneously small enough that the ambient neighborhoods corresponding to every empty intersection $U_j\cap U_k$ separated in the preceding subsection are also disjoint.
For two open sets on the regular locus, separate neighborhoods of the disjoint compact sets $\overline U_j,\overline U_k$; for a regular and a singular neighborhood, use $\overline U_j\cap\overline V_k=\emptyset$.
Continuity in the outer coordinates and the finiteness of the pairs allow positive widths with these properties.
Nonempty intersections $U_j\cap U_k$ are retained because their points also belong to $V_j\cap V_k$.
Thus, for every $j,k\in J$,
\[
 U_j\cap U_k=\emptyset\quad\Longleftrightarrow\quad V_j\cap V_k=\emptyset.
\]
At this stage fix all $\varepsilon_j,V_j$, keeping each $V_k$ near a singular point and its extension unchanged.

For every $j\in J_{\reg}$ and $a\in H^\infty(U_j)$, use on $V_j$ the extension of norm $1$ given by
\[
 (\ExtOp_j a)(z_j,w_j)=a(z_j).
\]
For every $k\in J_{\sing}$, use the bounded linear extension $\ExtOp_k\colon H^\infty(U_k)\to H^\infty(V_k)$ from Proposition~\ref{prop:polydisc-extension}.
Thus Condition III holds with
\begin{equation}\label{eq:extension-constant}
 D=\max\left\{1,\max_{k\in J_{\sing}}D_k\right\}.
\end{equation}
If $J_{\sing}=\emptyset$, put $D=1$.
Each $\ExtOp_j$ is also a section of the restriction map for all holomorphic functions in the structure sheaf, but no transverse expansion system relative to that section is required near a singular point.

\subsubsection{Choice of a common transverse radius}\label{subsec:testing-domain}
Fix the open sets $U_j,U_j^*\subset C$, ambient open sets $V_j$, defining functions $s_j$, and extensions chosen in \S\ref{subsec:singular-data}--\ref{subsec:ambient-patches}.
Without changing these data, we now choose only $\eta$ in Condition IV.

\medskip\noindent\textbf{The case $k\in J_{\reg}$.}
For $j,k\in J_{\reg}$, the set
\[
 K_{jk}=\overline U_j\cap\overline{U_k^*}
\]
is a compact subset of $\widetilde U_j\subset C_{\reg}$, where the outer coordinates of $\Psi_j$ are defined, and we have $\overline{U_k^*}\subset U_k\subset V_k$.
If $p=(z_j,0)\in K_{jk}$, then $p\in V_k$, so continuity and compactness give $\eta_{jk}>0$ such that
\[
 (z_j,w_j)\in V_k\quad
 ((z_j,0)\in K_{jk},\ |w_j|\leq\eta_{jk}).
\]
Choosing $\eta_{jk}<\varepsilon_j$ ensures that the points also lie in $V_j$ when $z_j\in B_j$.
If $K_{jk}=\emptyset$, there is no constraint.

\begin{figure}[H]
\centering
\includegraphics{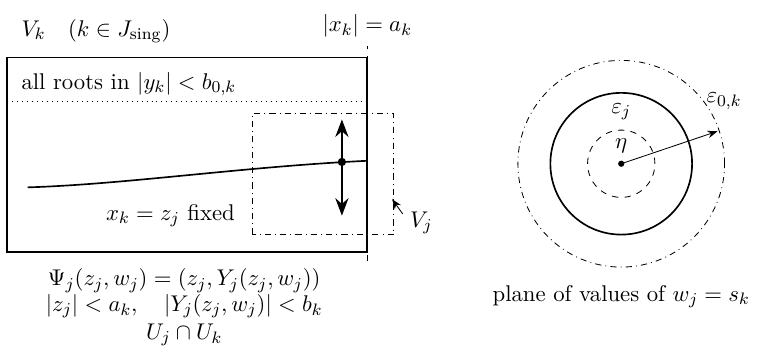}
\caption{Inclusion of transverse discs in a singular-point neighborhood.}
\label{fig:mixed-target}
\end{figure}

\medskip\noindent\textbf{The case $k\in J_{\sing}$.}
For $j\in J_{\reg}$ and $k\in J_{\sing}$, if $U_j\cap U_k$ is nonempty, then $U_j$ is one of the open sets chosen in \S\ref{subsec:ordinary-centers} on the annular region near the boundary of $U_k$.
In this case $z_j=x_k$ is fixed and $w_j=s_k$.
If $p=(z_j,0)\in U_k$, then $|z_j|<a_k$, and Lemma~\ref{lem:uniform-inverse} gives
\begin{equation}\label{eq:mixed-tube}
 |w_j|<\varepsilon_{0,k}
 \quad\Longrightarrow\quad
 |x_k(z_j,w_j)|=|z_j|<a_k,
 \quad |y_k(z_j,w_j)|<b_k.
\end{equation}
Hence $(z_j,w_j)\in V_k$.
Even as the base point approaches $|z_j|=a_k$, the disc of this radius remains in the actual extension domain $V_k$, since only the transverse variable varies while $z_j$ stays fixed.
In Figure~\ref{fig:mixed-target}, the bound $|y_k|<b_k$ is preserved while $x_k=z_j$ remains fixed.

Keeping $U_j,U_j^*,V_j,s_j,\ExtOp_j$ ($j\in J$) fixed,
choose $\eta>0$, independently of the induction degree, so that
\[
\begin{aligned}
 \eta&<\varepsilon_j &&(j\in J_{\reg}),\\
 \eta&<\eta_{jk} &&(j,k\in J_{\reg},\ K_{jk}\ne\emptyset),\\
 \eta&<\varepsilon_{0,k} &&(k\in J_{\sing}).
\end{aligned}
\]
Then~\eqref{eq:tube} holds for every $j\in J_{\reg}$ and $k\in J$, giving Condition IV.
The smaller cover consists of $\{U_j^*\}_{j\in J_{\reg}}$ covering $K_{\mathrm{out}}$ and $\{U_k^*=U_k\}_{k\in J_{\sing}}$ covering the remainder.
Together with the agreement of empty and nonempty intersections from \S\ref{subsec:ordinary-centers} and the fixed separation of the singular-point neighborhoods, this also gives Condition V.

\begin{table}[htbp]
\centering\small
\begin{tabular}{@{}p{1.1cm}>{\raggedright\arraybackslash}p{6.7cm}>{\raggedright\arraybackslash}p{7.3cm}@{}}
\toprule
Step & Data fixed at this step & Properties obtained\\\midrule
1 & Flat frames, $s_k=e_kP_k$, pairwise disjoint outer coordinate neighborhoods & First-order comparison; separation near singular points\\
2 & $a_{0,k}<a_{1,k}<a_k<a_k^+$, $b_{0,k}<b_k$, $V_k$ & Finite projections, $L^\infty$ extensions, inverse coordinates on annular regions\\
3 & A finite cover of $K_{\mathrm{out}}$ and one point of every nonempty intersection & Preservation of intersections of starred and intermediate open sets on $C$; projection coordinates\\
4 & Transverse widths $\varepsilon_j$ on the regular locus, $V_j$, extension operators and common bound $D$ & Separation of ambient neighborhoods over empty intersections on $C$; Stein property; regular extensions of norm $1$\\
5 & Common radius $\eta$; degree-independent constants $M,R$ from the fixed data & Transverse-disc inclusions and uniform Cauchy estimates\\\bottomrule
\end{tabular}
\caption{Order of dependence in the construction.}
\label{tab:construction}
\end{table}

\subsubsection{Completion of the proof of Proposition~\ref{prop:curve-cover}}\label{subsubsec:curve-cover-end}

Condition I follows from the Stein property, holomorphic extension, and defining functions compatible with the prescribed frames, together with the agreement of empty and nonempty intersections of the open sets $U_j$ on $C$ and the ambient neighborhoods $V_j$ ensured in \S\ref{subsec:ambient-patches}.
The product coordinates on the regular locus and extension by their projections give II.
Proposition~\ref{prop:polydisc-extension} and~\eqref{eq:extension-constant} give III.
The compactness argument for inclusion in regular neighborhoods and~\eqref{eq:mixed-tube} give IV.
Condition V follows from the agreement of empty and nonempty intersections of the starred and intermediate open sets on $C$ in \S\ref{subsec:ordinary-centers}, the covering property of the smaller cover, and the separation of the singular-point neighborhoods.
In the finite-order case, start with flat frames whose transitions are $m$-th roots of unity and use their restrictions on the annular regions.
The same construction then keeps the transitions in $\{t\in\C\mid t^m=1\}$.
When there are no singular points, omit the choices near singular points and perform the same construction starting with a finite cover of the non-singular curve $C$.
\hfill$\Box$\par

\subsection{Proofs of the main results}\label{subsec:main-proofs}
\begin{proof}[Proof of Theorem~\ref{thm:main}]
By Proposition~\ref{prop:curve-cover} and Corollary~\ref{cor:finite-monodromy}, (i) implies (ii).
Conversely, the local defining system in (ii) is of every type, so Remark~\ref{rem:formal-line-bundle} gives (i).
The equivalence of (ii) and (iii) follows from Lemma~\ref{prop:proper} below.
\end{proof}

\begin{lemma}\label{prop:proper}
Let $X$ be a complex manifold and let $Z\subset X$ be a connected compact reduced hypersurface.
Fix a unitary flat structure of finite order $m$ on its normal line bundle $N_{Z/X}$.
Unitary linearization of the local defining functions compatible with the prescribed flat structure is equivalent to the existence of a proper surjective holomorphic map $f\colon V\to\Delta$ from a neighborhood $V$ to the unit disc satisfying $f^*\{0\}=mZ$.
\end{lemma}
\begin{proof}
Choose the transitions of a linearized system to take values in $\{t\in\C\mid t^m=1\}$.
Then $u_j^m$ glue to a holomorphic function $f$ satisfying $\operatorname{div}(f)=mZ$.
The nonconstant holomorphic function $f$ is open, and its zero fiber is the compact set $Z$.
Applying \cite[Lemma 2.2]{KoiU24} and restricting the neighborhood therefore gives a proper surjective holomorphic map to a disc.
Rescale the disc to the unit disc.

Conversely, if $\operatorname{div}(f)=mZ$, then on sufficiently small coordinate neighborhoods we can write $f=h_js_j^m$ with $h_j\ne0$.
Choose a holomorphic $m$-th root of $h_j$ and put $u_j=h_j^{1/m}s_j$.
Then $u_j/u_k$ is locally constant with values in the $m$-th roots of unity.
The induced flat structure on $N_{Z/X}^{-1}$ is holomorphically isomorphic to the fixed one, and Corollary~\ref{cor:flat-hom} shows that the isomorphism is locally constant.
This change of frames makes the system compatible with the prescribed first-order comparison.
\end{proof}

\begin{proof}[Proof of Theorem~\ref{thm:main-diophantine}]\label{cor:curve-diophantine}
Let $C\subset S$ be the curve in the theorem.
Take the cover constructed in the proof of Proposition~\ref{prop:curve-cover}, whose restriction to $C$ refines $\{C\cap\widehat V_\lambda\}_{\lambda\in\Lambda}$.
Since the curve is locally irreducible at every point, Corollary~\ref{cor:unibranch-estimate} gives the uniform estimate~\eqref{eq:uniform-ueda-transfer} on this cover.
The extensions are bounded linear operators, so the Diophantine and infinite-type assumptions allow us to apply Corollary~\ref{cor:diophantine} with $r=1$.
Conversely, a linearized local defining system is of every type, and Remark~\ref{rem:formal-line-bundle} gives infinite type.
\end{proof}

\section{Applications and questions in general dimension and codimension}\label{sec:generalization}
As stated in \S\ref{sec:introduction}, in general dimension and codimension as well, Theorem~\ref{thm:criterion} gives linearization from infinite type if a cover and a local defining system satisfying Conditions I--V can be constructed and the estimate constants for correction coefficients satisfy the prescribed conditions.
The author does not know whether such covers can be constructed for general isolated singularities, but for certain local equations a construction similar to that in \S\ref{subsec:curve-cover-construction} is possible.
As one such example, we prove Corollary~\ref{cor:threefold-cusp}.

\subsection{Locally planar curves in threefolds}\label{subsec:threefold-proof}
The local model in Corollary~\ref{cor:threefold-cusp} is a plane curve embedded in $z=0$.
A bounded extension of a function on the plane curve can be used without introducing dependence on $z$.
We verify that local inverse coordinates with a common transverse width can also be chosen for a generating system compatible with the prescribed flat frames.

\begin{figure}[htbp]
\centering
\includegraphics{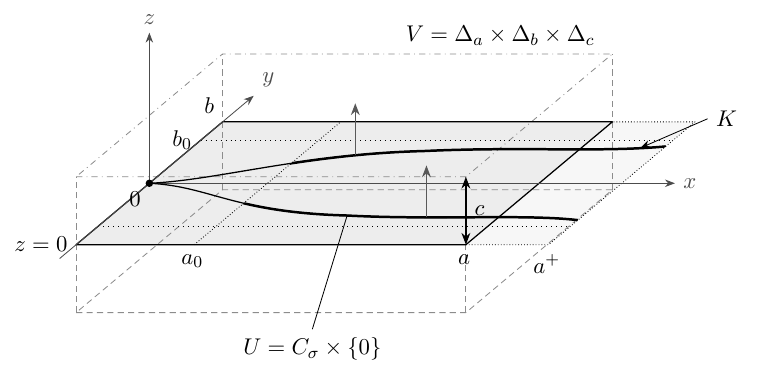}
\caption{Local data for the defining ideal $(\sigma(x,y),z)$.}
\label{fig:threefold-local-data}
\end{figure}

On a neighborhood $\Omega\subset\C^3$ of the origin, let $\sigma(x,y)$ be a defining function of a reduced plane curve through the origin, and let $\mathcal I_Z=(\sigma(x,y),z)$.
Write a generating system as
\[
 s=\begin{pmatrix}s^1\\s^2\end{pmatrix}
   =G(x,y,z)\begin{pmatrix}\sigma(x,y)\\z\end{pmatrix},
 \qquad G\colon\Omega\longrightarrow\GL(2,\C),
\]
where $G$ is holomorphic.
Choose plane coordinates as in \S\ref{subsec:local-extension-literature} and prepare $\sigma=eP$.
Here $e$ is nowhere zero and $P$ is a reduced monic polynomial in $y$.
First shrink $\Omega$ so that this representation holds holomorphically on the projection of $\Omega$.
Choose sufficiently small positive real numbers $b,c$ so that $\{0\}\times\overline\Delta_b\times\overline\Delta_c\subset\Omega$, and choose a real number $b_0$ with $0<b_0<b$. Then take $a^+>0$ sufficiently small so that $\overline\Delta_{a^+}\times\overline\Delta_b\times\overline\Delta_c\subset\Omega$, all roots of $P$ lie in $|y|<b_0$ for $|x|\leq a^+$, and the discriminant is nonzero for $0<|x|\leq a^+$.
Fix real numbers $a_0,a$ with $0<a_0<a<a^+$ and put
\[
 \begin{aligned}
 C_\sigma&:=\{(x,y)\in\Delta_a\times\Delta_b\mid\sigma(x,y)=0\},\\
 V&:=\Delta_a\times\Delta_b\times\Delta_c,\qquad
 U:=Z\cap V=C_\sigma\times\{0\},\\
 K&:=\{(x,y,0)\in\overline\Delta_{a^+}\times\overline\Delta_{b_0}\times\{0\}
       \mid a_0\leq|x|,\ P(x,y)=0\}.
 \end{aligned}
\]
Figure~\ref{fig:threefold-local-data} shows these local data, using the same plane projection as in Figure~\ref{fig:projection}.

The following holds for bounded linear extension and transverse coordinates.

\begin{lemma}\label{lem:cusp-product}
Let $\sigma,G,s,U,V,K$ and the radii be as fixed in this subsection.
\begin{enumerate}[label=(\roman*)]
\item The restriction map $H^\infty(V)\to H^\infty(U)$ admits a bounded linear section $\ExtOp\colon H^\infty(U)\to H^\infty(V)$.
\item There exists a common $\rho>0$ such that, for every $q=(x_q,y_q,0)\in K$, one can choose an open disc $B_q$ centered at $x_q$ and a holomorphic map
\[
 \Psi_q\colon B_q\times\Delta_\rho^2\longrightarrow\Omega,\qquad
 (\xi,w)\longmapsto(\xi,Y_q(\xi,w),Z_q(\xi,w))
\]
satisfying $\Psi_q(x_q,0)=q$, $s\circ\Psi_q(\xi,w)=w$, $|Y_q|<b$, and $|Z_q|<c$.
The map $\Psi_q$ is biholomorphic onto its image, and $\Psi_q(\xi,w)\in V$ whenever $|\xi|<a$.
\end{enumerate}
\end{lemma}
\begin{proof}
Let $\ExtOp_\sigma\colon H^\infty(C_\sigma)\to H^\infty(\Delta_a\times\Delta_b)$ be the bounded linear extension of Proposition~\ref{prop:polydisc-extension}.
Identify functions on $U$ with functions on $C_\sigma$, and define
\[
 (\ExtOp f)(x,y,z):=(\ExtOp_\sigma f)(x,y).
\]
Writing $D_\sigma$ for the operator norm of $\ExtOp_\sigma$, we have
\[
 \norm{\ExtOp f}_{L^\infty(V)}
 =\norm{\ExtOp_\sigma f}_{L^\infty(\Delta_a\times\Delta_b)}
 \leq D_\sigma\norm f_{L^\infty(U)},
\]
which proves (i).

On $Z$ we have $\sigma=z=0$, so the terms involving derivatives of $G$ vanish, and
\[
 \left.\begin{pmatrix}
 \dfrac{\partial s^1}{\partial y}&\dfrac{\partial s^1}{\partial z}\\[5pt]
 \dfrac{\partial s^2}{\partial y}&\dfrac{\partial s^2}{\partial z}
 \end{pmatrix}\right|_Z
 =G(x,y,0)\begin{pmatrix}
 \dfrac{\partial\sigma}{\partial y}(x,y)&0\\[5pt]0&1
 \end{pmatrix}.
\]
On $K$, the discriminant condition gives $\frac{\partial\sigma}{\partial y}=e\frac{\partial P}{\partial y}\ne0$, so this determinant is nonzero.
Thus the holomorphic inverse function theorem applies to $(x,y,z)\mapsto(x,s^1,s^2)$.
Since the closed polydisc lies inside $\Omega$, this also holds at points with $|x|=a^+$.
As in the proof of Lemma~\ref{lem:uniform-inverse}, restrict the domain of each local inverse map to the product of a base disc and a transverse bidisc, with image in $|y|<b,|z|<c$.
Shrink the base discs and choose finitely many inverse branches that still cover the compact set $K$; take a common $\rho>0$ smaller than their transverse widths.
For each $q$, restrict the base of an inverse branch containing it to a disc $B_q$ centered at $x_q$.
This gives (ii).
The first component remains $x=\xi$, so the final inclusion follows as well.
\end{proof}

This $\rho$ is a common width for the local inverse branches at the individual points; for closed transverse polydiscs, use $0<\eta<\rho$.
The constants depend on the fixed $\sigma,G$ and domains, but not on the function being extended or on the degree of the induction.

\begin{proof}[Proof of Corollary~\ref{cor:threefold-cusp}]
Fix flat conormal frames compatible with $N_{Z/X}\cong L\oplus L$.
In pairwise disjoint coordinate neighborhoods of the finitely many singular points $p_k$ ($k\in J_{\sing}$) of $Z$, generating systems lifting these frames can be written as $s_k=G_k{}^t(\sigma_k,z_k)$.
Since $G_k(p_k)$ is invertible, first restrict the neighborhoods so that $G_k$ is a holomorphic map to $\GL(2,\C)$.
By Lemma~\ref{lem:cusp-product}, for each $k$ fix the tridisc $V_k=\Delta_{a_k}\times\Delta_{b_k}\times\Delta_{c_k}$, the open set $U_k=Z\cap V_k$ on $Z$, a bounded linear extension, and local inverse coordinates of common width $\rho_k>0$.

Carry out the covering construction of \S\ref{subsec:curve-cover-construction}, replacing the transverse discs by bidiscs.
On the regular part meeting a singular-point neighborhood, use $(\xi,w)=(x_k,s_k)$; elsewhere, use product coordinates compatible with the prescribed flat frames.
The choice of the smaller cover in \S\ref{subsec:ordinary-centers} and of the widths in \S\ref{subsec:ambient-patches} gives agreement of empty and nonempty intersections for the open sets $U_j$ on $Z$ and the ambient neighborhoods $V_j$, and for the starred and intermediate open sets on $Z$.
These choices do not depend on the number of transverse variables and can be made without changing the domains near the singular points.
Thus Conditions I, II, and V hold.
Condition III follows from (i) of the lemma and extension depending only on the base variables on the regular locus.
For Condition IV, inclusion in a singular-point neighborhood follows from $x_k=\xi$ and $|Y_q|<b_k,|Z_q|<c_k$ in (ii), while inclusion in a regular neighborhood follows from the compactness argument in \S\ref{subsec:testing-domain}.
Taking $\eta>0$ smaller than the finitely many widths gives the same fixed data satisfying Conditions I--V.

If $L$ is torsion, apply Corollary~\ref{cor:finite-monodromy}.
In the Diophantine case, $Z$ is locally irreducible at every point, so the uniform estimate obtained from normalization in Corollary~\ref{cor:unibranch-estimate} allows us to apply Corollary~\ref{cor:diophantine}.
In either case, we obtain the asserted local defining system.
\end{proof}

\begin{remark}\label{rem:threefold-torsion}
In the torsion case of Corollary~\ref{cor:threefold-cusp}, the assumption that $Z$ is locally irreducible at every point can be omitted: the construction above and Corollary~\ref{cor:finite-monodromy} do not use it.
We retain it in the statement for simplicity, so that the torsion and Diophantine cases can be presented together.
\end{remark}

\subsection{Discussion}\label{sec:discussion}
We have constructed local bounded extensions from reduced plane curves and transverse coordinates compatible with the extension domains.
In light of the scope of these results, we now distinguish the questions that arise when passing to more general pairs $(Z, X)$ of a complex manifold $X$ and a compact reduced analytic subset $Z\subset X$. 

When a curve has several local branches at a point, pullback to the normalization may lose the gluing data of a unitary character.
To extend Theorem~\ref{thm:main-diophantine} beyond locally irreducible curves, we ask:
\begin{question}\label{q:general-curves}
Let $C$ be a connected compact reduced curve, and let $\mathcal U$ be a fixed finite Stein cover trivializing every unitary flat line bundle.
For a Euclidean distance $d$ on $\mathcal P(C)$, does~\eqref{eq:uniform-ueda-transfer} hold with a constant $K_{\mathcal P(C)}$ independent of $L\ne\mathbb I_C$?
\end{question}

To apply Theorem~\ref{thm:criterion} to more general hypersurfaces, we ask:
\begin{question}\label{q:higher-dimensional}
Let $X$ be a non-singular complex manifold and let $Z\subset X$ be a connected compact reduced hypersurface with only isolated singularities, and assume $N_{Z/X}\in\mathcal P(Z)$.
Can one always construct a cover and a local defining system satisfying Conditions I--V of \S\ref{subsec:common-setting}?
\end{question}
For finite projections with several base variables, branching remains away from the isolated singular points.
Thus the separation of roots used for curves cannot be applied unchanged along the entire boundary.
One must simultaneously consider the compatibility of the bounded extension domains with the transverse coordinates obtained by changing the projection.

The bundle $N_{Z/X}\otimes S^\nu N_{Z/X}^*$ is the coefficient bundle for both the degree-$\nu$ corrections and the $(\nu-1)$-st Ueda class.
Even for direct sums of line bundles, small divisors involving mixed powers occur, so estimates including those mixed powers are needed, rather than only Diophantine conditions on the individual line bundles.
Connecting the conditions of \cite{Koi20,GS} in the non-singular case with the bounded extensions near singular points constructed here remains a question.
\begin{question}\label{q:nonscalar}
Let $X$ be a non-singular complex manifold and let $Z\subset X$ be a connected compact reduced local complete intersection with only isolated singularities, with unitary flat normal bundle $N_{Z/X}$.
When the monodromy image is infinite and the normal bundle does not have scalar transitions, what arithmetic properties of the monodromy imply the condition on the solution constants in Theorem~\ref{thm:criterion}?
\end{question}

Although we mainly focused on a generalization of Ueda's linearization theorem, 
Ueda's results for curves of finite type, which concern strictly plurisubharmonic
functions tending to infinity along the curve and growth restrictions on
plurisubharmonic functions on punctured neighborhoods, are also important \cite[Theorems~1--2]{Ueda}. In this direction, we also ask: 
\begin{question}\label{q:finite-type-psh}
Let $S$ be a non-singular complex surface and let $C\subset S$ be a connected
compact reduced curve. Assume that $N_{C/S}\in\mathcal P(C)$ and that $(C,S)$
is of finite type $\mu$. Does there exist a neighborhood $V$ of $C$ and a
$C^\infty$ strictly plurisubharmonic function $\Phi\colon V\setminus C\to \R$ such that
$\Phi(p)\to+\infty$ as $p\to C$? To what extent do the growth conclusions of
\cite[Theorems~1--2]{Ueda} extend to this setting?
\end{question}

\setlength{\parskip}{0pt}
\end{document}